\documentclass{amsart}

\newtheorem{theorem}{Theorem}[section]
\newtheorem{lemma}[theorem]{Lemma}
\newtheorem{corollary}[theorem]{Corollary}

\theoremstyle{definition}
\newtheorem{definition}[theorem]{Definition}
\newtheorem{example}[theorem]{Example}

\newtheorem{proposition}[theorem]{Proposition}
\newtheorem{remark}[theorem]{Remark}

\numberwithin{equation}{section}

\usepackage{geometry}
\begin{document}
	
\title[]{2-Gauduchon-Einstein metrics on compact \\complex surfaces}
	
\author[]{Jieming Yang}
	
\address{Department of mathematics, Wenzhou University, Zhejiang, China.}
\email{20230120@wzu.edu.cn}
	
	
	
\thanks{The author thanks Professor Jixiang Fu. The author also thanks ChatGPT for the conversations, the literature searching, the calculation checks and the English writing. The author takes full responsibility for the manuscript.}
	
\date{}
	
\begin{abstract}
We study Gauduchon metrics on compact complex surfaces whose second Ricci form is a smooth real multiple of the metric for a single member of the Gauduchon family of connections $\left\{\nabla^t\right\}_{t\in\mathbb{R}}$. We extend the Vaisman rigidity theorem of Gauduchon and Ivanov from the Chern connection $\nabla^0$ to every fixed $t\in\bigl[-\tfrac12(1+\sqrt5),\,\tfrac12\bigr]$. Every non-K\"ahler solution in this interval is Vaisman on a Hopf surface and has positive constant Einstein factor. For $t\in\bigl[-1-\sqrt2,\,-\tfrac12(1+\sqrt5)\bigr)$, we give a two-sided estimate for the integral of the Einstein factor against the squared norm of the Gauduchon torsion (1,0)-form. The lower bound can be attained precisely on Inoue surfaces of type $S_M$ at $t=-\tfrac12(1+\sqrt{7})$ and on Inoue surfaces of type $S^+$ with real construction parameter or of type $S^-$ at $t=-2$. We also derive a Chern number identity valid for every real parameter. At the Bismut connection $\nabla^1$, we exhibit solutions with zero Einstein factor and nonclosed Lee form on on every isosceles Hopf surface, and solutions with negative constant Einstein factor on the indicated surfaces of types $S^+$ and $S^-$.
\end{abstract}
	
\maketitle
	
\section{Introduction}

Let $(X,\omega)$ be a connected compact Hermitian surface. Denote $\nabla$ and $\nabla^B$ to be the Chern and the Bismut connection \cite{Bismut}, respectively. For $t\in\mathbb{R}$, we consider Gauduchon's family of Hermitian connections \cite{Gauduchon97}
\[
\nabla^t=(1-t)\,\nabla+t\,\nabla^B.
\]
Thus $\nabla=\nabla^0$, $\nabla^{B}=\nabla^1$, and $\nabla^{1/2}$ is the orthogonal projection of the complexified Levi-Civita connection onto $T^{1,0}X$.

For a fixed $t\in\mathbb R$, we study the second Ricci form $\kappa_{\nabla^t}$ and the equation
\begin{equation}\label{11273}
	\kappa_{\nabla^t}=u\,\omega,
\end{equation}
where the Einstein factor $u$ is a smooth real function on $X$. For prescribed $u$, the operator 
\[
\omega\mapsto\kappa_{\nabla^t}-u\,\omega
\]
on the space of Hermitian metrics is strongly elliptic if and only if $t<\tfrac12$. We prove this assertion at the end of Section \ref{11072}.

We assume henceforth that $\omega$ is Gauduchon, that is, $\partial\bar\partial\,\omega=0$. Every Hermitian conformal class on $X$ contains such a metric, unique up to constant rescaling \cite{Gauduchon85}. At $t=0$, Gauduchon and Ivanov \cite[Theorem 2]{GI} proved that every non-K\"ahler solution of \eqref{11273} is Vaisman on a Hopf surface.

Theorems \ref{11301} and \ref{12102} extend this rigidity to every fixed $t\in\bigl[-\tfrac12(1+\sqrt5),\,\tfrac12\bigr]$. For each such $t$, every non-K\"ahler solution has parallel Lee form and lies on a Hopf surface, and its Einstein factor is a positive constant.

For $t\in\bigl[-1-\sqrt2,\,-\tfrac12(1+\sqrt5)\bigr)$, Theorem \ref{11306} determines the pairs $(t,X)$ for which a non-K\"ahler Gauduchon solution attains the lower bound in \eqref{11305}. The bound can be attained precisely on Inoue surfaces of type $S_M$ at $t=-\tfrac12(1+\sqrt7)$, and on Inoue surfaces of type $S^+$ with real construction parameter or of type $S^-$ at $t=-2$.

The distinction between the first and second Ricci contractions is already present for the Chern connection \cite{ACS}. In our earlier work \cite{Yang} on the first contraction
\[
\rho_{\nabla^t}=c\,\omega
\]
with constant $c$, we proved local conformal K\"ahlerness when $c=0$ and $t\ne0$, and K\"ahler-Einstein rigidity when $ct<0$ or, under the Gauduchon assumption, when $c>0$ and $t\geq\tfrac12$.

Write $\tau=\Lambda_{\omega}\partial\omega$ for the Gauduchon torsion (1,0)-form. On a surface, the Lee form is $\tau+\bar\tau$. A Hermitian metric $\omega$ is locally conformal K\"ahler if
\begin{equation}\label{06186}
\mathrm{d}(\tau+\bar{\tau})=0.
\end{equation}
Following \cite{Vaisman}, we call a locally conformal K\"ahler metric $\omega$ Vaisman if $\tau\not\equiv0$ and
\begin{equation}\label{06193}
\nabla^{\mathrm{LC}}(\tau+\bar\tau)=0,
\end{equation}
Here $\nabla^{\mathrm{LC}}$ is the complexified Levi-Civita connection of $\omega$.

On $\mathbb{C}^{2}\setminus\{0\}$, we use the name Boothby metric
\begin{equation}\label{12034}
	\omega_{B}=\sqrt{-1}\,\frac{\delta_{ij}}{\mid\!z\!\mid^{2}}\,\mathrm{d}z^{i}\wedge\mathrm{d}\bar{z}^{j}.
\end{equation}
It is invariant under $z\mapsto rUz$ for $r>0$ and $U\in U(2)$. We use the same name for the induced metric on quotients by such transformations.

We call a Hopf surface locally conformally flat-K\"{a}hler if it admits a Hermitian metric locally conformal to a flat K\"{a}hler metric \cite[Definition 5.5 and Proposition 5.6]{Calamai}. Following Chen and Zheng \cite{ChenZhengHopf}, we call a Hopf surface isosceles if it is biholomorphic to
\[
\left(\mathbb C^2\setminus\{0\}\right)/\langle A\rangle,\quad
A(z^1,z^2)=\left(\delta_1z^1,\,\delta_2z^2\right),\quad
0<\mid\!\delta_1\!\mid=\mid\!\delta_2\!\mid<1.
\]
We call a Hopf surface scalar if the generator can be chosen with $\delta_1=\delta_2$.

Our first estimate controls the integral of $u$ against $\mid\!\tau\!\mid^2$ in terms of $\int_X\mid\!\tau\!\mid^4$. In particular, throughout the parameter interval below, $u$ is positive somewhere on the set where $\tau$ is nonzero. Scalar integrals are taken with respect to $\frac{\omega^2}{2!}$.

\begin{theorem}\label{11274}
Let $\omega$ be a non-K\"ahler Gauduchon metric on a connected compact complex surface $X$. Fix $t\in\bigl(-1-\sqrt2,\, 2-\sqrt2\,\bigr]$. Suppose \eqref{11273} holds for some $u\in\mathcal{A}^{0}_{\mathbb{R}}(X)$. The following inequalities hold
\begin{equation}\label{11281}
0<\mu(t)\int_X\mid\!\tau\!\mid^4\,\leq\int_Xu\mid\!\tau\!\mid^2,
\end{equation}
where
\[
\mu(t)=
\begin{cases}
-\left(t^2+2t-1\right),
& t\in\bigl(-1-\sqrt{2},\,-\tfrac{1}{2}(1+\sqrt{7})\bigr), \\
(t-1)^2-4t^2\left(t^2+t-1\right),
& t\in\bigl[-\tfrac{1}{2}(1+\sqrt{7}),\,-\tfrac{1}{2}(1+\sqrt{5})\bigr),\\
(t-1)^2,
& t\in\bigl[-\tfrac{1}{2}(1+\sqrt{5}),\, 2-\sqrt{2}\,\bigr].
\end{cases}
\]
When $t=-\tfrac{1}{2}(1+\sqrt{5})$, equality holds in the second inequality in \eqref{11281} for every such metric.
\end{theorem}

On the subinterval where $\mu(t)=(t-1)^2$, the bound in \eqref{11281} has a geometric interpretation. For the nonpositive parameters in this subinterval, every non-K\"{a}hler Gauduchon solution is Vaisman. For the positive parameters, the same geometry is characterized by equality in \eqref{11281}.

\begin{theorem}\label{11301}
Let $\omega$ be a non-K\"ahler Gauduchon metric on a connected compact complex surface $X$. Fix $t\in\bigl[-\tfrac{1}{2}(1+\sqrt{5}),\, 2-\sqrt{2}\,\bigr]$. Suppose \eqref{11273} holds for some $u\in\mathcal{A}^{0}_{\mathbb{R}}(X)$. \begin{enumerate}
\item If $t\in\bigl[-\tfrac{1}{2}(1+\sqrt{5}),\,0\bigr]$, then $\omega$ is Vaisman.
			
\item If $t\in\bigl(0,\,2-\sqrt{2}\,\bigr]$, then $\omega$ is Vaisman if and only if
\[
(t-1)^2\int_X\mid\!\tau\!\mid^4=\int_X u\mid\!\tau\!\mid^2.
\]
\end{enumerate}
Whenever $\omega$ is Vaisman, $X$ is a Hopf surface, and
\[
u=(t-1)^2\mid\!\tau\!\mid^2
\]
is a positive constant. After rescaling $\omega$ by $t^2-t+1$ along the complex Lee line, the resulting metric lifts to a positive constant multiple of the Boothby metric on the universal cover. In particular, $X$ is a locally conformally flat-K\"{a}hler Hopf surface.
\end{theorem}

For the next range of negative parameters, the Vaisman value $(t-1)^2\int_X\mid\!\tau\!\mid^4$ is an upper bound. The lower bound has different equality cases among the surfaces constructed by Inoue \cite{Inoue}.

\begin{theorem}\label{11306}
Let $\omega$ be a non-K\"ahler Gauduchon metric on a connected compact complex surface $X$. Fix $t\in\bigl[-1-\sqrt{2},\,-\tfrac{1}{2}(1+\sqrt{5})\bigr)$. Suppose \eqref{11273} holds for some $u\in\mathcal{A}^0_{\mathbb R}(X)$. The following inequalities hold
\begin{equation}\label{11305}
-\left(t^2+2t-1\right)\int_X \mid\!\tau\!\mid^4
\leq\int_X u\mid\!\tau\!\mid^2
\leq(t-1)^2\int_X\mid\!\tau\!\mid^4.
\end{equation}
Equality for the upper bound in \eqref{11305} holds if and only if $\omega$ is Vaisman. In this case, $X$ is a locally conformally flat-K\"{a}hler Hopf surface, and
\[
u=(t-1)^2\mid\!\tau\!\mid^2
\]
is a positive constant. For each $t$ in this interval, the metric in Example \ref{11307} on a isosceles Hopf surface attains the upper bound.
		
If the equality holds for the lower bound in \eqref{11305}, then the following identities hold
\begin{equation}\label{12016}
\begin{split}
u &=-\left(t^2+2t-1\right)\mid\!\tau\!\mid^2,\\
\rho_\nabla &=-2\left(t^2+t-1\right)\sqrt{-1}\,\tau\wedge\bar\tau.
\end{split}
\end{equation}
The pairs $(t,X)$ for which the lower bound can be attained are precisely the following.
\begin{enumerate}
\item $t=-\tfrac{1}{2}(1+\sqrt{7})$, and $X$ is an Inoue surface of type $S_M$.
\item $t=-2$, and $X$ is either an Inoue surface of type $S^+$ with real construction parameter or an Inoue surface of type $S^-$.
\end{enumerate}
\end{theorem}

At $t=-1-\sqrt2$, the lower bound in \eqref{11305} is zero and equality is excluded by Theorem \ref{11306}. Hence $\int_Xu\mid\!\tau\!\mid^2>0$ at this endpoint as well.

The preceding bounds depend on the range of $t$. There is also an identity for every real $t$ relating the Einstein factor and the torsion to the Chern number $c_1(X)^2$.

For related identities involving the Chern curvature of a compact Hermitian surface, see \cite{Yang26}. For identities involving Bismut-Ricci curvature on compact Hermitian surfaces, see \cite{zhang}.

\begin{theorem}\label{12021}
Let $\omega$ be a Gauduchon metric on a connected compact complex surface $X$. Suppose \eqref{11273} holds for some $t\in\mathbb{R}$ and some $u\in\mathcal{A}^0_{\mathbb R}(X)$. The following identity holds
\[
2\pi^2\,c_1(X)^2+t^4\int_X\mid\!\tau\!\mid^4
=\int_X\left(u+(2t-1)\mid\!\tau\!\mid^2\right)^2
+(t-1)^2\int_X\mid\!\partial\tau\!\mid^2.
\]
\end{theorem}

At $t=0$, Gauduchon and Ivanov \cite[Theorem 2]{GI} proved that every non-K\"ahler Gauduchon solution of \eqref{11273} is Vaisman on a Hopf surface. At $t=1$, on every isosceles Hopf surface the Boothby metric in Example \ref{11307} and the metrics constructed in the proof of Theorem \ref{12024}(1) all solve \eqref{11273} with $u\equiv0$. The Boothby metric has parallel Lee form, whereas the latter metrics have nonclosed Lee form. Certain Inoue surfaces also admit solutions with negative Einstein constant.

\begin{theorem}\label{12024}
Let $\omega$ be a non-K\"ahler Gauduchon metric on a connected compact complex surface $X$. Suppose \eqref{11273} holds for $t=1$ and some $u\in\mathcal{A}^0_{\mathbb R}(X)$.
\begin{enumerate}
\item Suppose that $X$ admits no K\"ahler metrics. Then either $u\equiv0$ and $X$ is a Hopf surface, or $u\not\equiv0$ and
\[
\int_X u\mid\!\tau\!\mid^2\leq-\frac12\int_X u^2<0.
\]
In the latter case, equality in the first inequality holds if and only if $c_1(X)^2=0$. The coefficient $\tfrac12$ is sharp. Every isosceles Hopf surface admits a Gauduchon solution of \eqref{11273} with $t=1$, $u\equiv0$, and nonclosed Lee form.

\item If $u\leq0$ on $X$ and $u^{-1}(0)$ is finite, then
\[
H^0\left(X,K_X^{-m}\right)=0
\]
for every integer $m\geq1$. In particular, $X$ cannot be a Hopf surface. Every Inoue surface of type $S^+$ with real construction parameter and every Inoue surface of type $S^-$ admits a Gauduchon solution of \eqref{11273} with $t=1$ and $u=-\tfrac12$ whose Lee form is closed and nonparallel.
\end{enumerate}
\end{theorem}

Ye \cite{Ye} proved that on a compact complex manifold any pluriclosed metric satisfying the first Bismut-Einstein equation with nonzero Einstein constant is K\"{a}hler.

For small positive $t$, we use the degree of the canonical bundle $K_X$ with respect to $\omega$. The resulting estimate shows that for $t\in(0, t_c]$, a nonconstant Einstein factor can occur only on a rational surface. Here $t_c$ is the unique real zero of
\[
p(t)=1-3t+4t^2-3t^3.
\]
Denote $\delta=1-t-t^2$.

\begin{theorem}\label{12041}
Let $\omega$ be a non-K\"ahler Gauduchon metric on a connected compact complex surface $X$. Suppose \eqref{11273} holds for some $t\in(0, t_c]$ and some $u\in\mathcal{A}^0_{\mathbb R}(X)$. Then
\[
\begin{split}
-2\pi\deg_\omega K_X
&=2\int_X\left(u+t\mid\!\tau\!\mid^2\right)\\
&>\left(t^2-t+1+\left(p(t)/\delta\right)^{1/2}\right)
\int_X\mid\!\tau\!\mid^2.
\end{split}
\]
Moreover, exactly one of the following holds.
\begin{enumerate}
\item $X$ is a locally conformally flat-K\"{a}hler Hopf surface, $\omega$ is Vaisman, and
\[
u=(t-1)^2\mid\!\tau\!\mid^2
\]
is a positive constant.

\item $X$ is a rational surface with
\[
1\le c_1(X)^2\le 9.
\]
\end{enumerate}
\end{theorem}

Suppose the rational alternative in Theorem \ref{12041} occurs. For $t\in\bigl(0, \tfrac12\bigr]$, a Bochner estimate for a (2,0)-form gives a strict inequality opposite to the Hodge index bound. This excludes that alternative up to and including $t=\tfrac12$.

\begin{theorem}\label{12102}
Let $\omega$ be a non-K\"ahler Gauduchon metric on a connected compact complex surface $X$. Suppose \eqref{11273} holds for some $t\in(0, \tfrac12]$ and some $u\in\mathcal{A}^0_{\mathbb R}(X)$. Then $X$ is a locally conformally flat-K\"{a}hler Hopf surface, $\omega$ is Vaisman, and
\[
u=(t-1)^2\mid\!\tau\!\mid^2
\]
is a positive constant.
\end{theorem}

At $t=\tfrac12$, the rigidity conclusion for Gauduchon solutions thus persists even though the operator in \eqref{11273}, with $u$ prescribed, loses strong ellipticity on the space of Hermitian metrics.

Section \ref{11072} fixes the curvature conventions and defines the two Gauduchon-Ricci forms. Sections \ref{11073}-\ref{12013} establish the weighted estimates for the Einstein factor and characterize their equality cases on Hopf and Inoue surfaces. Section \ref{12106} relates these torsion integrals to $c_1(X)^2$ and treats the Bismut parameter. Section \ref{12107} gives the degree estimate for $K_X$ and excludes the rational case for $t\in\left(0, \tfrac12\right]$.

\section{Preliminaries}\label{11072}
Let $X$ be a complex manifold with $\dim_{\mathbb{C}}X=n\geq2$. Let
	\[
	\omega=\sqrt{-1}g_{i\bar{j}}\mathrm{d}z^{i}\wedge\mathrm{d}\bar{z}^{j}
	\]
be a Hermitian metric on $X$.

Denote $\nabla$ to be the Chern connection of $\omega$. Denote the Chorisdorffel symbol of $\nabla$ by
	\[
	\Gamma^{p}_{ik}=g^{p\bar{j}}\partial_{k}g_{i\bar{j}}.
	\]
Denote the complex Laplacian by
\[
\Delta=\sqrt{-1}\Lambda_{\omega}\partial\bar{\partial}.
\]
	
The Chern connection $\nabla$ is the unique Hermitian connection satisfying $\nabla^{0,1}=\bar\partial$. Then
	\[
	\nabla_{k}\left(\frac{\partial}{\partial z^{i}}\right)
	=\Gamma^{p}_{ik}\frac{\partial}{\partial z^{p}}, \quad
	\nabla_{\bar{l}}\left(\frac{\partial}{\partial z^{i}}\right)=0,
	\]
where $\nabla_{k}=\nabla_{\frac{\partial}{\partial z^{k}}}$ and $\nabla_{\bar{l}}=\nabla_{\frac{\partial}{\partial\bar{z}^{l}}}$ denote the covariant derivatives of $\nabla$ along the vector fields $\frac{\partial}{\partial z^{k}}$ and $\frac{\partial}{\partial\bar{z}^{l}}$. In the calculations below, we use $\nabla$ as the reference connection for the Gauduchon family $\left\{\nabla^t\right\}_{t\in\mathbb{R}}$.
	
	For every $\theta=\theta_{\bar{l}}\mathrm{d}\bar{z}^{l}\in\mathcal{A}^{0,1}(X)$, we have
	\[
	\partial_{k}\theta_{\bar{l}}=\nabla_{k}\theta_{\bar{l}},\quad \partial_{\bar{l}}\bar{\theta}_{\bar{k}}=\nabla_{\bar{l}}\bar{\theta}_{\bar{k}}.
	\]
	These terms may be used interchangeably.
	
	The torsion tensor of $\nabla$ is
	\[
	T=T_{ki\bar{j}}\mathrm{d}z^{k}\otimes\mathrm{d}z^{i}\otimes\mathrm{d}\bar{z}^{j},
	\]
	where
	\begin{equation}\label{11033}
		T_{ki\bar{j}}=\partial_{k}g_{i\bar{j}}-\partial_{i}g_{k\bar{j}}.
	\end{equation}
	Denote
	\[
	T^{p}_{ki}=g^{p\bar{j}}T_{ki\bar{j}}=\Gamma^{p}_{ik}-\Gamma^{p}_{ki}
	\]
	and
	\[
	T_{k}=T^{i}_{ki}=g^{i\bar{j}}T_{ki\bar{j}}.
	\]
	Then the torsion (1,0)-form is
	\[
	\tau=\Lambda_{\omega}\partial\omega=T_{k}\mathrm{d}z^{k}.
	\]
	
	Since each Hermitian metric $\omega$ satisfies
	\begin{equation}\label{06041}
		\partial\omega^{n-1}=\tau\wedge\omega^{n-1},
	\end{equation}
	$\omega$ is Gauduchon if and only if (e.g., section 7.1 in \cite{LT})
	\begin{equation}\label{10111}
		0=\mid\!\tau\!\mid^{2}+g^{k\bar{l}}\nabla_{\bar{l}}T_{k}.
	\end{equation}
	where
	\[
	\mid\!\tau\!\mid^{2}=g^{k\bar{l}}T_{k}\bar{T}_{l}, \quad g^{k\bar{l}}\nabla_{\bar{l}}T_{k}=g^{k\bar{l}}\nabla_{k}\bar{T}_{l}.
	\]
	In particular, for $n=2$, we obtain from \eqref{11033} and \eqref{06041} that
	\begin{equation}\label{11034}
		T_{ki\bar{j}}=T_{k}g_{i\bar{j}}-T_{i}g_{k\bar{j}},
	\end{equation}
	which implies that for tensors $\mathcal{S}_{i}$, $\mathcal{S}_{i\bar{j}}$,
	\begin{equation}\label{11272}
		\begin{split}
			\nabla_k\mathcal{S}_{i}-\nabla_i\mathcal{S}_{k}
			&=\partial_k\mathcal{S}_{i}-\partial_i\mathcal{S}_{k}+\mathcal{S}_{k}T_i-\mathcal{S}_{i}T_k,\\
			\nabla_{\bar l}\mathcal{S}_{i\bar{j}}-\nabla_{\bar j}\mathcal{S}_{i\bar{l}}
			&=\partial_{\bar l}\mathcal{S}_{i\bar{j}}-\partial_{\bar j}\mathcal{S}_{i\bar{l}}+\mathcal{S}_{i\bar{l}}\bar{T}_{j}-\mathcal{S}_{i\bar{j}}\bar{T}_{l}.
		\end{split}
	\end{equation}
	We also denote the norms
	\[
	\mid\!\mathcal{T}_{i\bar{l}}\!\mid^2=g^{i\bar j}g^{k\bar l}\mathcal{T}_{i\bar{l}}\bar{\mathcal{T}}_{j\bar{k}}, \quad
	\mid\!\nabla_{k}\mathcal{T}_{i}\!\mid^2
	=g^{i\bar j}g^{k\bar l}\nabla_{k}\mathcal{T}_{i}\nabla_{\bar{l}}\mathcal{T}_{\bar{j}}.
	\]
	
	Integration by parts will be used frequently. Let $(X, \omega)$ be a compact Hermitian manifold. For $\theta=\theta_{\bar{l}}\mathrm{d}\bar{z}^{l}\in\mathcal{A}^{0,1}(X)$, we obtain from \eqref{06041} that
	\[
	\begin{split}
		0
		& = n\int_{X}\sqrt{-1}\mathrm{d}\left(\left(\theta-\bar{\theta}\right)\wedge\omega^{n-1}\right)\\
		& = n\int_{X}\sqrt{-1}\left(\partial\theta-\bar{\partial}\bar{\theta}+\tau\wedge\theta+\bar{\theta}\wedge\bar{\tau}\right)\wedge\omega^{n-1}\\
		& = \int_{X}2\operatorname{Re}\left(g^{k\bar{l}}\left(\nabla_{k}\theta_{\bar{l}}+T_{k}\theta_{\bar{l}}\right)\right)\omega^{n}.
	\end{split}
	\]
	For simplicity, we may omit the volume form $\tfrac{\omega^{n}}{n!}$ hereafter.
	
	Let $(X, \omega)$ be a Hermitian manidfold. The curvature $R_{\nabla}$ of $\nabla$ is
	\[
	R_{\nabla}=\nabla\circ\nabla\in\mathcal{A}^{1,1}\left(\mathrm{End}\left(T^{1,0}X\right)\right).
	\]
	Locally, we calculate
	\[
	R_{\nabla}=\bar{\partial}\left(\partial gg^{-1}\right)^{T}
	=R^{p}_{ik\bar{l}}\,\mathrm{d}z^{k}\wedge\mathrm{d}\bar{z}^{l}\otimes\mathrm{d}z^{i}\otimes\frac{\partial}{\partial z^{p}},
	\]
	where (see page 12 in \cite{Kobayashi})
	\[
		R^{p}_{ik\bar{l}}=g^{p\bar{j}}\left(-\partial_{\bar{l}}\partial_{k}g_{i\bar{j}}+g^{m\bar{n}}\partial_{\bar{l}}g_{m\bar{j}}\partial_{k}g_{i\bar{n}}\right).
	\]
	Denote
	\[
	R_{i\bar{j}k\bar{l}}=g_{p\bar{j}}R^{p}_{ik\bar{l}}.
	\]
	Then we have $R_{i\bar{j}k\bar{l}}=\bar{R}_{j\bar{i}l\bar{k}}$. The following Bianchi type identities are well-known (e.g., \cite{SW}):
	\begin{equation}\label{11022}
		\begin{split}
			R_{i\bar{j}k\bar{l}}-R_{k\bar{j}i\bar{l}}
			&=\nabla_{\bar{l}}T_{ik\bar{j}}, \\
			R_{i\bar{j}k\bar{l}}-R_{k\bar{l}i\bar{j}}
			&=\nabla_{\bar{j}}T_{ik\bar{l}}+\nabla_{k}\bar{T}_{jl\bar{i}}.
		\end{split}
	\end{equation}
	
	The first and second Ricci curvatures of $\nabla$ are (e.g., \cite{Kobayashi})
	\[
	R_{i\bar{j}}=g^{k\bar{l}}R_{k\bar{l}i\bar{j}}, \quad 
	K_{i\bar{j}}=g^{k\bar{l}}R_{i\bar{j}k\bar{l}}.
	\]
	To each of these, we can associate a real (1, 1)-form
	\[
	\rho_{\nabla}=\sqrt{-1}\,R_{i\bar{j}}\,\mathrm{d}z^{i}\wedge\mathrm{d}\bar{z}^{j}, \quad
	\kappa_{\nabla}=\sqrt{-1}\,K_{i\bar{j}}\,\mathrm{d}z^{i}\wedge\mathrm{d}\bar{z}^{j}.
	\]
	There are two scalar curvatures:
	\[
	s=g^{i\bar{j}}g^{k\bar{l}}R_{i\bar{j}k\bar{l}}, \quad
	\hat{s}=g^{i\bar{l}}g^{k\bar{j}}R_{i\bar{j}k\bar{l}}.
	\]
	
	The Bismut connection $\nabla^{B}$ is given in \cite{Bismut}:
	\[
	\nabla^{B}_{k}\left(\frac{\partial}{\partial z^{i}}\right)
	=\Gamma^{p}_{ki}\frac{\partial}{\partial z^{p}},\quad
	\nabla^{B}_{\bar{l}}\left(\frac{\partial}{\partial z^{i}}\right)
	=g^{p\bar{q}}\bar{T}_{lq\bar{i}}\frac{\partial}{\partial z^{p}}.
	\]
	Then for $t\in\mathbb{R}$, the Gauduchon connection $\nabla^{t}$ is given in \cite{Gauduchon97}:
	\[
	\nabla^{t}_{k}\left(\frac{\partial}{\partial z^{i}}\right)
	=\left((1-t)\Gamma^{p}_{ik}+t\,\Gamma^{p}_{ki}\right)\frac{\partial}{\partial z^{p}},\quad
	\nabla^{t}_{\bar{l}}\left(\frac{\partial}{\partial z^{i}}\right)
	=t\,g^{p\bar{q}}\bar{T}_{lq\bar{i}}\frac{\partial}{\partial z^{p}}.
	\]
	
	The curvature $F^{t}$ of $\nabla^{t}$ is
	\[
	F^{t}= \left(\tfrac{1}{2}\,F^{p}_{imk}\,\mathrm{d}z^{m}\wedge\mathrm{d}z^{k}+\tfrac{1}{2}\,F^{p}_{i\bar{n}\bar{l}}\,\mathrm{d}\bar{z}^{n}\wedge\mathrm{d}\bar{z}^{l}
	+F^{p}_{ik\bar{l}}\,\mathrm{d}z^{k}\wedge\mathrm{d}\bar{z}^{l}\right)\otimes\frac{\partial}{\partial z^{p}}\otimes\mathrm{d}z^{i},
	\]
	where (e.g., \cite[Theorem A.2]{WY})
	\[
	F^{p}_{ik\bar{l}}= R^{p}_{ik\bar{l}}+t\,g^{p\bar{j}}\left(\nabla_{\bar{l}}T_{ki\bar{j}}+\nabla_{k}\bar{T}_{lj\bar{i}}\right) +t^{2}\,g^{p\bar{j}}g^{m\bar{n}}\left(T_{ki\bar{n}}\bar{T}_{lj\bar{m}}-T_{mk\bar{j}}\bar{T}_{nl\bar{i}}\right).
	\]
	Then we have
	\begin{equation}\label{11271}
		F^{t}_{i\bar{j}k\bar{l}}
		=g_{p\bar{j}}F^{p}_{ik\bar{l}}
		=R_{i\bar{j}k\bar{l}}+t\,\left(\nabla_{\bar{l}}T_{ki\bar{j}}+\nabla_{k}\bar{T}_{lj\bar{i}}\right) +t^{2}\,g^{p\bar{q}}\left(T_{ki\bar{q}}\bar{T}_{lj\bar{p}}-T_{pk\bar{j}}\bar{T}_{ql\bar{i}}\right).
	\end{equation}
	Denote
	\[
	F^{1}_{i\bar{j}}=g^{k\bar{l}}F^{t}_{k\bar{l}i\bar{j}}, \quad
	F^{2}_{i\bar{j}}=g^{k\bar{l}}F^{t}_{i\bar{j}k\bar{l}}.
	\]
	We obtain from \eqref{11271} that
	\begin{equation}\label{11293}
	\begin{split}
	F^{1}_{i\bar{j}}=g^{k\bar{l}}F^{t}_{k\bar{l}i\bar{j}}
	&=R_{i\bar{j}}+t(\nabla_{\bar{j}}T_{i}+\nabla_{i}\bar{T}_{j}),\\
	F^{2}_{i\bar{j}}=g^{k\bar{l}}F^{t}_{i\bar{j}k\bar{l}}
	&= K_{i\bar{j}}+tg^{k\bar{l}}(\nabla_{\bar{l}}T_{ki\bar{j}}+\nabla_{k}\bar{T}_{lj\bar{i}})\\
	& \quad +t^{2}g^{k\bar{l}}g^{p\bar{q}}(T_{ki\bar{q}}\bar{T}_{lj\bar{p}}-T_{pk\bar{j}}\bar{T}_{ql\bar{i}}).
	\end{split}
	\end{equation}

	According to the terminology of \cite{ACS}, we adopt the following definitions.
	\begin{definition}\label{10112}
		Let $(X, \omega)$ be a Hermitian manifold. Fix $t\in\mathbb R$. The first and second Gauduchon-Ricci curvature (1,1)-forms of $\nabla^t$ are given, respectively, by
		\[
		\rho_{\nabla^{t}}=\sqrt{-1}\,F^{1}_{i\bar{j}}\,\mathrm{d}z^{i}\wedge\mathrm{d}\bar{z}^{j},\quad
		\kappa_{\nabla^{t}}=\sqrt{-1}\,F^{2}_{i\bar{j}}\,\mathrm{d}z^{i}\wedge\mathrm{d}\bar{z}^{j}.
		\]
		If there is some $u\in\mathcal{A}^{0}_{\mathbb{R}}(X)$ such that
		\[
		\rho_{\nabla^{t}}=u\,\omega,
		\]
		then $\omega$ is called (weak) 1-Gauduchon-Einstein. If there is some $u\in\mathcal{A}^{0}_{\mathbb{R}}(X)$ such that
		\[
		\kappa_{\nabla^{t}}=u\,\omega,
		\]
		then $\omega$ is called (weak) 2-Gauduchon-Einstein.
	\end{definition}

We end this section by a proof of the the strong ellipticity for \eqref{11273}.
\begin{proof}[Proof of the strong ellipticity for \eqref{11273}]
Let $h=(h_{i\bar j})$ be a Hermitian metric variation, and let $L_t$ denote the linearization of $F^2_{i\bar j}-u\,g_{i\bar j}$ at $g$.
	
The second Chern-Ricci tensor $K_{i\bar j}$ has principal part $-g^{k\bar l}\partial_k\partial_{\bar l}g_{i\bar j}$, as in the proof of \cite[Proposition 4.1]{StreetsTian}. Substituting the torsion formula \eqref{11033} into \eqref{11293}, we obtain the second-order part of $L_t h$:
\[
-g^{k\bar l}\left((1-2t)\,\partial_k\partial_{\bar l}h_{i\bar j} +t\,\partial_i\partial_{\bar l}h_{k\bar j} +t\,\partial_k\partial_{\bar j}h_{i\bar l}\right).
\]
Indeed, the terms quadratic in the torsion contribute at most first derivatives of $h$, and the prescribed factor $u$ contributes only the zeroth-order term $-u\, h_{i\bar j}$.

Fix a nonzero real covector $\xi$ at $x\in X$ with $\xi^{1,0}=\xi_i\,\mathrm{d}z^i$. The principal symbol is
\[
\left(\sigma_2(L_t)(\xi)\,h\right)_{i\bar j}
=(1-2t)\,g^{k\bar l}\xi_k\bar{\xi}_l\,h_{i\bar j}
+t\,g^{k\bar l}\left(h_{i\bar{l}}\xi_k\bar{\xi}_j+h_{k\bar j}\xi_i\bar{\xi}_l\right).
\]
Since $h$ is Hermitian, taking the inner product with $h$ gives
\[
\begin{split}
\left\langle\sigma_2(L_t)(\xi)\,h,\,h\right\rangle
&=g^{i\bar j}g^{k\bar l}g^{p\bar q}\left((1-2t)\,h_{i\bar q}h_{p\bar j}\xi_k\bar{\xi}_l+2t\,h_{i\bar q}h_{k\bar j}\xi_p\bar{\xi}_l\right)\\
&\geq\min\{1,1-2t\}\,g^{i\bar j}g^{k\bar l}g^{p\bar q}h_{i\bar q}h_{p\bar j}\xi_k\bar{\xi}_l,
\end{split}
\]
where we have used the Cauchy-Schwarz inequality taking the sign of $t$ into account. This proves strong ellipticity for $t<\tfrac12$.

For $t\geq\tfrac12$, take
\[
h_{i\bar j}
=g_{i\bar j}
-\frac{\xi_i\bar{\xi}_j}{g^{k\bar l}\xi_k\bar{\xi}_l}.
\]
On a complex surface this tensor has rank one and satisfies
$g^{k\bar l}h_{k\bar j}\bar{\xi}_l=0$. Hence
\[
\left\langle\sigma_2(L_t)(\xi)\,h,\,h\right\rangle
=(1-2t)g^{i\bar j}g^{k\bar l}g^{p\bar q}h_{i\bar q}h_{p\bar j}\xi_k\bar{\xi}_l\leq0.
\]
Thus strong ellipticity holds if and only if $t<\tfrac12$.
\end{proof}

\section{Proof of Theorem \ref{11274}}\label{11073}
	
In this section, we derive integral identities for the Chern derivatives of the torsion form $\tau$, which may be of independent interests. For a Gauduchon solution of \eqref{11273}, these identities give the lower bound for $\int_X u\mid\!\tau\!\mid^2$ in Theorem \ref{11274}.
	
	\begin{lemma}[(4.10) in \cite{Yang26}]\label{091310}
		Let $(X, \omega)$ be a compact Hermitian surface. The following identity holds
		\[
		\int_{X}\mid\!\partial\tau\!\mid^{2}=\int_{X}\mid\!\nabla''\tau\!\mid^{2}-\int_{X}\left(g^{k\bar{l}}\nabla_{\bar{l}}T_{k}\right)^{2}.
		\]
	\end{lemma}
	\begin{proof}
		By \eqref{11272}, we have
		\[
		\partial\tau
		=\frac{1}{2}\,\left(\partial_{k}T_{i}-\partial_{i}T_{k}\right)\,\mathrm{d}z^{k}\wedge\mathrm{d}z^{i}
		=\frac{1}{2}\,\left(\nabla_{k}T_{i}-\nabla_{i}T_{k}\right)\,\mathrm{d}z^{k}\wedge\mathrm{d}z^{i},
		\]
		which implies
		\begin{equation}\label{09132}
			\begin{split}
				2\mid\!\partial\tau\!\mid^{2}
				& = g^{i\bar{j}}g^{k\bar{l}}\left(\nabla_{k}T_{i}-\nabla_{i}T_{k}\right)\left(\nabla_{\bar{l}}\bar{T}_{j}-\nabla_{\bar{j}}\bar{T}_{l}\right)\\
				& = 2\mid\!\nabla'\tau\!\mid^{2}-2\operatorname{Re}\left(g^{i\bar{j}}g^{k\bar{l}}\nabla_{k}T_{i}\nabla_{\bar{j}}\bar{T}_{l}\right).
			\end{split}
		\end{equation}
		
		For the first term on the right hand side of (\ref{09132}), integration by parts yields
		\begin{equation}\label{09133}
			2\int_{X}\mid\!\nabla'\tau\!\mid^{2}=-\int_{X}2\operatorname{Re}\left(g^{i\bar{j}}g^{k\bar{l}}\nabla_{\bar{l}}\nabla_{k}T_{i}\bar{T}_{j}\right)
			-\int_{X}2\operatorname{Re}\left(g^{i\bar{j}}g^{k\bar{l}}\nabla_{k}T_{i}\bar{T}_{j}\bar{T}_{l}\right),
		\end{equation}
		where
		\begin{equation}\label{10091}
			\begin{split}
				-\int_{X}2\operatorname{Re}\left(g^{i\bar{j}}g^{k\bar{l}}\nabla_{\bar{l}}\nabla_{k}T_{i}\bar{T}_{j}\right)
				& = 2\int_{X}\mid\!\nabla''\tau\!\mid^{2}+\int_{X}2\operatorname{Re}\left(g^{i\bar{j}}g^{k\bar{l}}\nabla_{\bar{l}}T_{i}T_{k}\bar{T}_{j}\right)\\
				& \quad -\int_{X}2\operatorname{Re}\left(g^{i\bar{j}}g^{k\bar{l}}K_{i\bar{l}}T_{k}\bar{T}_{j}\right).
			\end{split}
		\end{equation}
		
		For the second term on the right hand side of (\ref{09132}), integration by parts yields
		\begin{equation}\label{09135}
				\int_{X}2\operatorname{Re}\left(g^{i\bar{j}}g^{k\bar{l}}\nabla_{k}T_{i}\nabla_{\bar{j}}\bar{T}_{l}\right)
				= -\int_{X}2\operatorname{Re}\left(g^{i\bar{j}}g^{k\bar{l}}\left(\nabla_{\bar{j}}\nabla_{k}T_{i}+\nabla_{k}T_{i}\bar{T}_{j}\right)\bar{T}_{l}\right).
		\end{equation}
		By \eqref{11022} and \eqref{11272},
		\begin{equation}\label{10092}
			\begin{split}
				-\int_{X}2\operatorname{Re}\left(g^{i\bar{j}}g^{k\bar{l}}\nabla_{\bar{j}}\nabla_{k}T_{i}\bar{T}_{l}\right)
				& = -\int_{X}2\operatorname{Re}\left(g^{i\bar{j}}g^{k\bar{l}}\left(\nabla_{k}\nabla_{\bar{j}}T_{i}+R^{p}_{ik\bar{j}}T_{p}\right)\bar{T}_{l}\right)\\
				& =
				-2\int_{X}g^{i\bar{j}}g^{k\bar{l}}K_{i\bar{l}}T_{k}\bar{T}_{j}+2\int_{X}\left(g^{k\bar{l}}\nabla_{\bar{l}}T_{k}\right)^{2}\\
				& \quad +\int_{X}2\operatorname{Re}\left(g^{i\bar{j}}g^{k\bar{l}}\nabla_{\bar{l}}T_{i}T_{k}\bar{T}_{j}\right).
			\end{split}
		\end{equation}
		We obtain from \eqref{09133}, \eqref{10091}, \eqref{09135} and \eqref{10092} that
		\[
		2\int_{X}\mid\!\nabla'\tau\!\mid^{2}
		-\int_{X}2\operatorname{Re}\left(g^{i\bar{j}}g^{k\bar{l}}\nabla_{k}T_{i}\nabla_{\bar{j}}\bar{T}_{l}\right)
		=2\int_{X}\mid\!\nabla''\tau\!\mid^{2}
		-2\int_{X}\left(g^{k\bar{l}}\nabla_{\bar{l}}T_{k}\right)^{2},
		\]
		which together with \eqref{09132} implies the conclusion.
	\end{proof}
	\begin{lemma}[(4.12) in \cite{Yang26}]\label{09137}
			Let $(X, \omega)$ be a compact Hermitian surface. The following identity holds
			\[
			\int_{X}2\operatorname{Re}\left(g^{i\bar{j}}g^{k\bar{l}}\nabla_{\bar{l}}T_{i}\nabla_{\bar{j}}T_{k}\right)
			=2\int_{X}\left(g^{k\bar{l}}\nabla_{\bar{l}}T_{k}\right)^{2}.
			\]
			\end{lemma}
		\begin{proof}
			Integration by parts yields
			\[
				\begin{split}
					\int_{X}2\operatorname{Re}\left(g^{i\bar{j}}g^{k\bar{l}}\nabla_{\bar{l}}T_{i}\nabla_{\bar{j}}T_{k}\right)
					& = -\int_{X}2\operatorname{Re}\left(g^{i\bar{j}}g^{k\bar{l}}\left(\nabla_{\bar{l}}\nabla_{\bar{j}}T_{k}+\nabla_{\bar{j}}T_{k}\bar{T}_{l}\right)T_{i}\right).
				\end{split}
			\]
			We obtain from \eqref{11272} that
			\begin{equation*}
				\begin{split}
					-\int_{X}2\operatorname{Re}\left(g^{i\bar{j}}g^{k\bar{l}}\nabla_{\bar{l}}\nabla_{\bar{j}}T_{k}T_{i}\right)
					& = \int_{X}2\operatorname{Re}\left(g^{i\bar{j}}g^{k\bar{l}}\nabla_{\bar{j}}T_{k}T_{i}\bar{T}_{l}\right)+2\int_{X}\left(g^{k\bar{l}}\nabla_{\bar{l}}T_{k}\right)^{2}.
				\end{split}
			\end{equation*}
			Combining the above identities yields the conclusion.
		\end{proof}
		
		\begin{lemma}\label{09292}
			Let $(X, \omega)$ be a compact Hermitian surface. The following identity holds
			\[
			\int_{X}g^{i\bar{j}}g^{k\bar{l}}\nabla_{k}T_{i}\nabla_{\bar{j}}\bar{T}_{l}
			=\int_{X}\mid\!\nabla'\tau\!\mid^{2}-\int_{X}\mid\!\nabla''\tau\!\mid^{2}+\int_{X}(g^{k\bar{l}}\nabla_{\bar{l}}T_{k})^{2}.
			\]
		\end{lemma}
		\begin{proof}
			Integration by parts yields
			\begin{equation}\label{11282}
				\begin{split}
					-\int_{X}2\operatorname{Re}\left(g^{i\bar{j}}g^{k\bar{l}}\nabla_{k}T_{i}\bar{T}_{j}\bar{T}_{l}\right)
					& = 2\int_{X}\mid\!\tau\!\mid^{2}\left(\mid\!\tau\!\mid^{2}+g^{k\bar{l}}\nabla_{\bar{l}}T_{k}\right)\\
					& \quad +\int_{X}2\operatorname{Re}\left(g^{i\bar{j}}g^{k\bar{l}}\nabla_{k}\bar{T}_{j}T_{i}\bar{T}_{l}\right).
				\end{split}
			\end{equation}
			Inserting the above identity and (\ref{10092}) into (\ref{09135}) yields
			\begin{equation}\label{09201}
				\begin{split}
					\int_{X}g^{i\bar{j}}g^{k\bar{l}}\nabla_{k}T_{i}\nabla_{\bar{j}}\bar{T}_{l}
					& = -\int_{X}g^{i\bar{j}}g^{k\bar{l}}K_{i\bar{l}}T_{k}\bar{T}_{j}
					+\int_{X}\mid\!\tau\!\mid^{2}\left(\mid\!\tau\!\mid^{2}+g^{k\bar{l}}\nabla_{\bar{l}}T_{k}\right)\\
					& \quad +\int_{X}2\operatorname{Re}\left(g^{i\bar{j}}g^{k\bar{l}}\nabla_{\bar{l}}T_{i}T_{k}\bar{T}_{j}\right)
					+\int_{X}\left(g^{k\bar{l}}\nabla_{\bar{l}}T_{k}\right)^{2}.
				\end{split}
			\end{equation}
			
We calculate the Bochner formula,
\[
\Delta\mid\!\tau\!\mid^{2}
= 2\operatorname{Re}\left(g^{i\bar{j}}g^{k\bar{l}}\nabla_{k}\nabla_{\bar{l}}T_{i}\bar{T}_{j}\right)+g^{i\bar{j}}g^{k\bar{l}}K_{i\bar{l}}T_{k}\bar{T}_{j}+\mid\!\nabla'\tau\!\mid^{2}+\mid\!\nabla''\tau\!\mid^{2}.
\]
Integration by parts yields
\begin{equation}\label{11275}
\begin{split}
	\int_{X}\mid\!\tau\!\mid^{2}\left(\mid\!\tau\!\mid^{2}+g^{k\bar{l}}\nabla_{\bar{l}}T_{k}\right)
	& 
	=-\int_{X}2\operatorname{Re}\left(g^{i\bar{j}}g^{k\bar{l}}\nabla_{\bar{l}}T_{i}T_{k}\bar{T}_{j}\right)
	+\int_{X}g^{i\bar{j}}g^{k\bar{l}}K_{i\bar{l}}T_{k}\bar{T}_{j}\\
	& \quad
	+\int_{X}\mid\!\nabla'\tau\!\mid^{2}-\int_{X}\mid\!\nabla''\tau\!\mid^{2}.
\end{split}
\end{equation}
			which implies
			\begin{equation}\label{09202}
				\begin{split}
					\int_{X}\mid\!\nabla'\tau\!\mid^{2}-\int_{X}\mid\!\nabla''\tau\!\mid^{2}
					& = -\int_{X}g^{i\bar{j}}g^{k\bar{l}}K_{i\bar{l}}T_{k}\bar{T}_{j}
					+\int_{X}\mid\!\tau\!\mid^{2}\left(\mid\!\tau\!\mid^{2}+g^{k\bar{l}}\nabla_{\bar{l}}T_{k}\right)\\
					& \quad +\int_{X}2\operatorname{Re}\left(g^{i\bar{j}}g^{k\bar{l}}\nabla_{\bar{l}}T_{i}T_{k}\bar{T}_{j}\right).
				\end{split}
			\end{equation}
			Cmbining (\ref{09201}) and (\ref{09202}) yields the conclusion.
		\end{proof}
		
		\begin{lemma}\label{091311}
				Let $(X, \omega)$ be a compact Hermitian surface. The following identity holds
				\[
				\int_{X}2\operatorname{Re}\left(g^{i\bar{j}}g^{k\bar{l}}R_{i\bar{l}}\nabla_{\bar{j}}T_{k}\right)
				=2\int_{X}s\,g^{k\bar{l}}\nabla_{\bar{l}}T_{k}.
				\]
			\end{lemma}
			\begin{proof}
				Since $\rho_{\nabla}$ is $\mathrm{d}$-closed, we have
				\[
				0=\int_{X}\rho_{\nabla}\wedge\sqrt{-1}\left(\partial\bar{\tau}-\bar{\partial}\tau\right)
				=\int_{X}\left(2s\,g^{k\bar{l}}\nabla_{\bar{l}}T_{k}
				-2\operatorname{Re}\left(g^{i\bar{j}}g^{k\bar{l}}R_{i\bar{l}}\nabla_{\bar{j}}T_{k}\right)\right),
				\]
				which implies the conclusion.
			\end{proof}
			
			\begin{lemma}\label{09174}
				Let $(X, \omega)$ be a compact Hermitian surface. The following identity holds
				\[
				\int_{X}g^{i\bar{j}}g^{k\bar{l}}R_{i\bar{l}}T_{k}\bar{T}_{j}
				=\int_{X}\mid\!\nabla''\tau\!\mid^{2}-\int_{X}\mid\!\nabla'\tau\!\mid^{2}+\int_{X}\mid\!\tau\!\mid^{2}\left(\mid\!\tau\!\mid^{2}+2\,g^{k\bar{l}}\nabla_{\bar{l}}T_{k}\right).
				\]
			\end{lemma}
			\begin{proof}
				By \eqref{11034} and \eqref{11022},
				\[
						g^{i\bar{j}}g^{k\bar{l}}K_{i\bar{l}}T_{k}\bar{T}_{j}
						= g^{i\bar{j}}g^{k\bar{l}}R_{i\bar{l}}T_{k}\bar{T}_{j}
						+2\operatorname{Re}\left(g^{i\bar{j}}g^{k\bar{l}}\nabla_{\bar{l}}T_{i}T_{k}\bar{T}_{j}\right)
						-\mid\!\tau\!\mid^{2}g^{k\bar{l}}\nabla_{\bar{l}}T_{k}.
				\]
				Combining this identity with \eqref{11275} yields the conclusion.
			\end{proof}
			
			\begin{corollary}\label{11276}
				Let $(X,\omega)$ be a compact Hermitian surface. The following identities hold
				\begin{align*}
				\int_X\mid\!\nabla_{\bar l}T_i+\nabla_i\bar T_l\!\mid^2
				&=2\int_X\mid\!\partial\tau\!\mid^2
				+4\int_X\left(g^{k\bar{l}}\nabla_{\bar{l}}T_{k}\right)^{2},\\
				\int_X\mid\!\nabla_kT_i+\nabla_iT_k\!\mid^2
				&=4\int_X\mid\!\nabla_kT_i\!\mid^2
				-2\int_X\mid\!\nabla_{\bar{l}}T_i\!\mid^2
				+2\int_X\left(g^{k\bar{l}}\nabla_{\bar{l}}T_{k}\right)^{2}.
			\end{align*}
			\end{corollary}
			\begin{proof}
				Since
				\[
				\mid\!\nabla_{\bar l}T_i+\nabla_i\bar T_l\!\mid^2
				=2\mid\!\nabla_{\bar l}T_i\!\mid^2+2\operatorname{Re}\left(g^{i\bar{j}}g^{k\bar{l}}\nabla_{\bar{l}}T_{i}\nabla_{\bar{j}}T_{k}\right),
				\]
				the first identity follows from Lemmas \ref{091310} and \ref{09137}.
				
				Since
				\[
				\mid\!\nabla_kT_i+\nabla_iT_k\!\mid^2
				=2\mid\!\nabla_kT_i\!\mid^2
				+2g^{i\bar{j}}g^{k\bar{l}}\nabla_{k}T_{i}\nabla_{\bar{j}}\bar{T}_{l},
				\]
				the second identity follows from Lemma \ref{09292}.
			\end{proof}
			
			\begin{proposition}\label{11277}
				Let $(X,\omega)$ be a compact Gauduchon surface. Fix $t\in\mathbb R$.
				If \eqref{11273} holds, then the following identities hold
				\[
					\begin{split}
						\int_Xu\mid\!\tau\!\mid^2
						& = (t-1)^2\int_X\mid\!\tau\!\mid^4
						+(t^2-t+1)\int_X\mid\!\partial\tau\!\mid^2\\
						& \quad -t^2\int_X
						\left\lvert\nabla_{\bar l}T_i+\mid\!\tau\!\mid^2g_{i\bar l}-T_i\bar T_l
						\right\rvert^2,\\
						\left(t^2-1\right)\int_X\mid\!\partial\tau\!\mid^2
						&=\left(t^2+t-1\right)\int_X\left\lvert
						\nabla_{\bar l}T_i+\mid\!\tau\!\mid^2g_{i\bar l}-T_i\bar T_l
						\right\rvert^2-\int_X\mid\!\nabla'\tau\!\mid^2.
					\end{split}
				\]
			\end{proposition}
			
\begin{proof}
By \eqref{10111}, \eqref{11034}, \eqref{11022} and \eqref{11293}, on a Gauduchon surface equation \eqref{11273} is equivalent to the following identity:
\begin{equation}\label{11278}
R_{i\bar{j}}
=\left(u+\left(t^2+2t-1\right)\mid\!\tau\!\mid^2\right)g_{i\bar{j}}
+(t-1)\left(\nabla_{\bar j}T_i+\nabla_i\bar T_j\right)-2t^2\,T_i\bar T_j,
\end{equation}
which implies
\[
s=2u+2t\mid\!\tau\!\mid^2.
\]
				
				For the first formula, we obtain from \eqref{11278} that
				\[
				\begin{split}
					\int_X2\operatorname{Re}\left(
					g^{i\bar j}g^{k\bar l}R_{i\bar l}\nabla_{\bar j}T_k
					\right)
					& = (t-1)\int_X\mid\!\nabla_{\bar l}T_i+\nabla_i\bar T_l\!\mid^2
					-2t^2\int_X2\operatorname{Re}\!\left(g^{i\bar j}g^{k\bar l}
					\nabla_{\bar l}T_i\,T_k\bar T_j\right)\\
					&\quad -2\int_Xu\mid\!\tau\!\mid^2
					-2\left(t^2+2t-1\right)\int_X\mid\!\tau\!\mid^4.
				\end{split}
				\]
				By \eqref{10111},
				\[
				\left\lvert\nabla_{\bar l}T_i+\mid\!\tau\!\mid^2g_{i\bar l}-T_i\bar T_l
				\right\rvert^2
				=\mid\!\nabla_{\bar l}T_i\!\mid^2
				+\mid\!\tau\!\mid^2g^{k\bar l}\nabla_{\bar l}T_k
				-2\operatorname{Re}\left(g^{i\bar j}g^{k\bar l}
				\nabla_{\bar l}T_i\,T_k\bar T_j\right).
				\]
				Integrating this identity and using \eqref{10111} and Lemma \ref{091310} yields
				\begin{equation}\label{11279}
					\int_X 2\operatorname{Re}\!\left(
					g^{i\bar j}g^{k\bar l}\nabla_{\bar l}T_i\,T_k\bar T_j
					\right)
					=\int_X\mid\!\partial\tau\!\mid^2
					-\int_X\left\lvert\nabla_{\bar l}T_i+\mid\!\tau\!\mid^2g_{i\bar l}-T_i\bar T_l
					\right\rvert^2.
				\end{equation}
				Applying \eqref{10111} and the first identity in Corollary \ref{11276} yields
				\[
				\begin{split}
					\int_X2\operatorname{Re}\left(
					g^{i\bar j}g^{k\bar l}R_{i\bar l}\nabla_{\bar j}T_k
					\right)
					& = -2\int_Xu\mid\!\tau\!\mid^2-2\left(t^2+1\right)\int_X\mid\!\tau\!\mid^4
					-2\left(t^2-t+1\right)\int_X\mid\!\partial\tau\!\mid^2\\
					& \quad +2t^2\int_X\left\lvert
					\nabla_{\bar l}T_i+\mid\!\tau\!\mid^2g_{i\bar l}-T_i\bar T_l
					\right\rvert^2.
					\end{split}
				\]
				While we obtain from Lemma \ref{091311} that
				\[
				\int_X2\operatorname{Re}\left(
				g^{i\bar j}g^{k\bar l}R_{i\bar l}\nabla_{\bar j}T_k
				\right)
				=-4\int_Xu\mid\!\tau\!\mid^2-4t\int_X\mid\!\tau\!\mid^4.
				\]
				Comparing the last two identities yields the first desired formula.
				
				For the second formula, we obtain from \eqref{10111}, Lemmas \ref{091310} and \ref{09174} that
				\[
					\int_X g^{i\bar j}g^{k\bar l}R_{i\bar l}T_k\bar T_j
					=\int_X\mid\!\partial\tau\!\mid^2-\int_X\mid\!\nabla'\tau\!\mid^2.
				\]
				While we also obtain from \eqref{11278} and \eqref{11279} that
				\[
				\begin{split}
					\int_X g^{i\bar j}g^{k\bar l}R_{i\bar l}T_k\bar T_j
					& = \int_Xu\mid\!\tau\!\mid^2-(t-1)^2\int_X\mid\!\tau\!\mid^4
					+(t-1)\int_X\mid\!\partial\tau\!\mid^2\\
					& \quad 
					+(1-t)\int_X\left\lvert
					\nabla_{\bar l}T_i+\mid\!\tau\!\mid^2g_{i\bar l}-T_i\bar T_l
					\right\rvert^2.
				\end{split}
				\]
				Comparing the last two identities and substituting the first formula just proved for the term $\int_Xu\mid\!\tau\!\mid^2$, we obtain the second desired formula.
			\end{proof}
			
\begin{proof}[Proof of Theorem \ref{11274}]
	Let $\omega$ be a non-K\"ahler Gauduchon metric on a connected compact complex surface $X$ satisfying \eqref{11273}.
	
	Eliminating the term
	\[
	\int_X\left\lvert
	\nabla_{\bar l}T_i+\mid\!\tau\!\mid^2g_{i\bar l}-T_i\bar T_l
	\right\rvert^2
	\]
	from the two identities in Proposition \ref{11277} and applying
	Lemma \ref{091310} and Corollary \ref{11276} yields
	\begin{equation}\label{113017}
		\begin{split}
			4
			&\left(t^2+t-1\right)\int_X\left((t-1)^2\mid\!\tau\!\mid^2-u\right)\mid\!\tau\!\mid^2\\
			&=t^2\int_X\mid\!\nabla_kT_i+\nabla_iT_k\!\mid^2+2\left(t^2-4t+2\right)\int_X\mid\!\partial\tau\!\mid^2.
		\end{split}
	\end{equation}
	
	By Lemma \ref{091310} and Corollary \ref{11276}, we have
	\[
	\int_X\mid\!\nabla_kT_i+\nabla_iT_k\!\mid^2
	=4\int_X\mid\!\nabla'\tau\!\mid^2-2\int_X\mid\!\partial\tau\!\mid^2,
	\]
	which together with Proposition \ref{11277} yields
	\[
	\begin{split}
		\int_X\mid\!\nabla_kT_i+\nabla_iT_k\!\mid^2
		-2(2t-1)\int_X\mid\!\partial\tau\!\mid^2
		& =4\int_X\mid\!\nabla'\tau\!\mid^2-4t\int_X\mid\!\partial\tau\!\mid^2\\
		& =4\left(t^2+t-1\right)
		\Bigl(-\int_X\mid\!\partial\tau\!\mid^2\\
		& \quad+\int_X\left\lvert
		\nabla_{\bar l}T_i+\mid\!\tau\!\mid^2g_{i\bar l}-T_i\bar T_l
		\right\rvert^2\Bigr).
	\end{split}
	\]
	By \eqref{10111}, \eqref{11282} and \eqref{11279},
	\[
	\begin{split}
		\int_X\left\lvert
		\nabla_{\bar l}T_i+\mid\!\tau\!\mid^2g_{i\bar l}-T_i\bar T_l
		\right\rvert^2
		-\int_X\mid\!\partial\tau\!\mid^2
		& =-\int_X 2\operatorname{Re}\left(
		g^{i\bar j}g^{k\bar l}\nabla_{\bar l}T_i\,T_k\bar T_j\right)\\
		& =\int_X 2\operatorname{Re}\left(
		g^{i\bar j}g^{k\bar l}\nabla_kT_i\,\bar T_l\bar T_j\right).
	\end{split}
	\]
	By Corollary \ref{11276}, we get
	\[
	\begin{split}
		\int_X\left\lvert\nabla_{\bar l}T_i+\nabla_i\bar T_l
		+2T_i\bar T_l\right\rvert^2
		& =\int_X\mid\!\nabla_{\bar l}T_i+\nabla_i\bar T_l\!\mid^2
		+4\int_X\mid\!\tau\!\mid^4\\
		& \quad+4\int_X2\operatorname{Re}\left(g^{i\bar j}g^{k\bar l}
		\nabla_{\bar l}T_i\,T_k\bar T_j\right)\\
		& =2\int_X\mid\!\partial\tau\!\mid^2+8\int_X\mid\!\tau\!\mid^4\\
		& \quad-4\int_X 2\operatorname{Re}\left(
		g^{i\bar j}g^{k\bar l}\nabla_kT_i\,\bar T_l\bar T_j\right),
	\end{split}
	\]
	which together with the above identities yields
	\begin{equation}\label{113019}
	\begin{split}
		\int_X\mid\!\nabla_kT_i+\nabla_iT_k\mid\!^2-2(2t-1)\int_X\mid\!\partial\tau\!\mid^2
		& = 4\left(t^2+t-1\right)\int_X2\operatorname{Re}\left(g^{i\bar j}g^{k\bar l}\nabla_kT_i\bar T_l\bar T_j\right)\\
		& = \left(t^2+t-1\right)\Bigl(8\int_X\mid\!\tau\!\mid^4
		+2\int_X\mid\!\partial\tau\!\mid^2\\
		& \quad -\int_X\left\lvert\nabla_{\bar l}T_i+\nabla_i\bar T_l
		+2T_i\bar T_l\right\rvert^2\Bigr).
	\end{split}
	\end{equation}
	
	For $t\in\bigl(-1-\sqrt{2},\,-\tfrac{1}{2}(1+\sqrt{5})\bigr)$, we have
	\[
	t^2+t-1>0,\quad t^2-4t+2>0, \quad t^2+2t-2<0.
	\]
	Combining \eqref{113017} and \eqref{113019} yields
	\begin{equation}\label{113020}
	\begin{split}
		\int_X\left((t-1)^2\mid\!\tau\!\mid^2-u\right)\mid\!\tau\!\mid^2
		&=2t^2\int_X\mid\!\tau\!\mid^{4}
		+\frac{1}{2}\left(t^2+2t-2\right)\int_X\mid\!\partial\tau\!\mid^2\\
		&\quad-\frac{t^2}{4}\int_X\left\lvert\nabla_{\bar l}T_i+\nabla_i\bar T_l
		+2T_i\bar T_l\right\rvert^2\\
		&\leq2t^2\int_X\mid\!\tau\!\mid^{4}.
	\end{split}
	\end{equation}
	
	Since $t<1$, we obtain from \eqref{113017} and \eqref{113019} that
	\begin{equation}\label{12011}
	\begin{split}
		0
		&\leq\int_X\left((t-1)^2\mid\!\tau\!\mid^2-u\right)\mid\!\tau\!\mid^2\\
		&=t^2\int_X 2\operatorname{Re}\left(
		g^{i\bar j}g^{k\bar l}\nabla_kT_i\bar T_j\bar T_l\right)
		+(t-1)\int_X\mid\!\partial\tau\!\mid^2\\
		&\leq t^2\int_X\operatorname{Re}\left(g^{i\bar j}g^{k\bar l}\left(\nabla_kT_i+\nabla_iT_k\right)\bar T_j\bar T_l\right).
	\end{split}
	\end{equation}
	By the Cauchy-Schwarz inequality,
	\[
	\begin{aligned}
		\int_X\operatorname{Re}\left(g^{i\bar j}g^{k\bar l}\left(\nabla_kT_i+\nabla_iT_k\right)\bar T_j\bar T_l\right)
		&\leq\left(\int_X\mid\!\tau\!\mid^4\right)^{1/2}\left(\int_X\mid\!\nabla_kT_i+\nabla_iT_k\!\mid^2\right)^{1/2}.
	\end{aligned}
	\]
	Combining these inequalities yields
	\[
	\left(\int_X\left((t-1)^2\mid\!\tau\!\mid^2-u\right)\mid\!\tau\!\mid^2\right)^2
	\leq t^4\int_X\mid\!\tau\!\mid^4\int_X\mid\!\nabla_kT_i+\nabla_iT_k\!\mid^2.
	\]
	By \eqref{113017}, we get
	\[
	t^2\int_X\mid\!\nabla_kT_i+\nabla_iT_k\!\mid^2
	\leq 4\left(t^2+t-1\right)\int_X\left((t-1)^2\mid\!\tau\!\mid^2-u\right)\mid\!\tau\!\mid^2.
	\]
	Combining the above two inequalities yields
	\[
	\left(\int_X\left((t-1)^2\mid\!\tau\!\mid^2-u\right)\mid\!\tau\!\mid^2\right)^2
	\leq 4t^2\left(t^2+t-1\right)\int_X\mid\!\tau\!\mid^4
	\int_X\left((t-1)^2\mid\!\tau\!\mid^2-u\right)\mid\!\tau\!\mid^2.
	\]
	Combining the above inequality with \eqref{113020} yields
	\[
	\int_X u\mid\!\tau\!\mid^2
	\geq\Bigl((t-1)^2-t^2\min\Bigl\{2,\,4\left(t^2+t-1\right)\Bigr\}\Bigr)\int_X\mid\!\tau\!\mid^4.
	\]
	
	The two terms in the minimum agree at $t=-\tfrac12(1+\sqrt7)$. The minimum equals $2$ for the first interval and $4\left(t^2+t-1\right)$ for the second. In both cases the coefficient is at least
	\[
	(t-1)^2-2t^2=-\left(t^2+2t-1\right)>0.
	\]
	This proves \eqref{11281} for the first two intervals.
	
The middle identity in \eqref{12011} is also valid at $t=-\tfrac12(1+\sqrt5)$. Indeed, the first identity of Proposition \ref{11277} and the contraction identity used in deriving \eqref{113019} give, for all $t$,
\[
\int_X\left((t-1)^2\mid\!\tau\!\mid^2-u\right)\mid\!\tau\!\mid^2
=t^2\int_X2\operatorname{Re}\left(g^{i\bar j}g^{k\bar l}\nabla_kT_i\,\bar T_j\bar T_l\right)+(t-1)\int_X\mid\!\partial\tau\!\mid^2.
\]

By \eqref{113017}, we have
	\[
	0=t^2\int_X\mid\!\nabla_kT_i+\nabla_iT_k\!\mid^2
	+2\left(t^2-4t+2\right)\int_X\mid\!\partial\tau\!\mid^2.
	\]
	Since both coefficients are positive, it follows that
	\[
	\nabla_kT_i+\nabla_iT_k=0,\quad \partial\tau=0.
	\]
	Inserting these into the identity in \eqref{12011} yields
	\[
	\int_X u\mid\!\tau\!\mid^2
	=\left(-\tfrac{1}{2}(1+\sqrt{5})-1\right)^2\int_X\mid\!\tau\!\mid^4.
	\]
	Hence every such metric attains equality in the second inequality of
	\eqref{11281} at $t=-\tfrac{1}{2}(1+\sqrt{5})$.

	Finally, for $t\in\bigl(-\tfrac{1}{2}(1+\sqrt{5}),\, 2-\sqrt{2}\,\bigr]$, we have
	\[
	t^2+t-1<0,\quad t^2-4t+2\geq0.
	\]
	We obtain from \eqref{113017} that
	\[
	\int_X u\mid\!\tau\!\mid^2\geq(t-1)^2\int_X\mid\!\tau\!\mid^4>0,
	\]
	which proves \eqref{11281} for the last interval.
\end{proof}

\section{Proof of Theorem \ref{11301}}\label{11309}

In this section, rescaling a Vaisman solution along the complex Lee line gives a second Chern-Einstein metric, to which the Gauduchon-Ivanov classification applies. We then use the identities in Section \ref{11073} to determine when the Lee form must be parallel in the parameter range of Theorem \ref{11301}.

Let $(X,\omega)$ be a Hermitian surface. The local expresstion of the complexified Levi-Civita connection $\nabla^{\mathrm{LC}}$ of $\omega$ on $X$ is (e.g., \cite{WY})
\begin{equation}\label{11291}
	\begin{split}
		\nabla^{\mathrm{LC}}(\tau+\bar{\tau})
		& = \nabla_{k}T_{i}\mathrm{d}z^{k}\otimes\mathrm{d}z^{i}+\nabla_{\bar{l}}\bar{T}_{j}\mathrm{d}\bar{z}^{l}\otimes\mathrm{d}\bar{z}^{j}\\
		& \quad +\left(\nabla_{k}\bar{T}_{j}+\mid\!\tau\!\mid^{2}g_{k\bar{j}}-T_{k}\bar{T}_{j}\right)\mathrm{d}z^{k}\otimes\mathrm{d}\bar{z}^{j}\\
		& \quad +\left(\nabla_{\bar{l}}T_{i}+\mid\!\tau\!\mid^{2}g_{i\bar{l}}-T_{i}\bar{T}_{l}\right)\mathrm{d}\bar{z}^{l}\otimes\mathrm{d}z^{i}.
	\end{split}
\end{equation}

\begin{lemma}\label{11302}
	Let $(X, \omega)$ be a connected compact non-K\"{a}hler Vaisman surface. If \eqref{11273} holds for some $t\in\mathbb R$ and $u\in\mathcal A^0_{\mathbb R}(X)$, then
	\[
	u=(t-1)^2\mid\!\tau\!\mid^2
	\]
	is a constant. The Hermitian metric
	\begin{equation}\label{11303}
		\tilde{\omega}
		=\omega+t(t-1)\,\sqrt{-1}\,\frac{\tau\wedge\bar{\tau}}{\mid\!\tau\!\mid^2}
	\end{equation}
	is Vaisman and second Chern-Einstein:
	\[
	\kappa_{\tilde{\nabla}}=\left(t^{2}-t+1\right)\mid\!\tau\!\mid^2\tilde{\omega}.
	\]
\end{lemma}
\begin{proof}
	We obtain from $\tau+\bar\tau$ is a nonzero parallel 1-form that
	\[
	\mid\!\tau+\bar\tau\!\mid^{2}=2\mid\!\tau\!\mid^{2}
	\]
	is a positive constant. While by \eqref{11291}, we get
	\begin{equation}\label{11292}
	\nabla_{k}T_{i}=0, \quad
	\nabla_{\bar{l}}T_{i}+\mid\!\tau\!\mid^{2}g_{i\bar{l}}-T_{i}\bar{T}_{l}=0.
	\end{equation}
	Taking the trace of the second identity in \eqref{11292} gives \eqref{10111}, which implies $\omega$ is Gauduchon.
	
	By \eqref{11273}, \eqref{06186}, \eqref{11034}, \eqref{11022}, \eqref{11293} and \eqref{11292}, we get
	\[
	\begin{split}
	\left(u-(t-1)^2\mid\!\tau\!\mid^2\right)\omega
	&=\rho_{\nabla}
	-2\left(t^2-t+1\right)\left(\mid\!\tau\!\mid^2\omega-\sqrt{-1}\,\tau\wedge\bar{\tau}\right)\\
	&=\rho_{\nabla}-2\left(t^2-t+1\right)\sqrt{-1}\,\mathrm{d}\tau,
	\end{split}
	\]
	which together with \eqref{06041} implies
	\[
	\begin{split}
	0
	& =\mathrm{d}\left(\left(u-(t-1)^2\mid\!\tau\!\mid^2\right)\omega\right)\\
	& =\left(\mathrm{d}\left(u-(t-1)^2\mid\!\tau\!\mid^2\right)
	+\left(u-(t-1)^2\mid\!\tau\!\mid^2\right)\left(\tau+\bar{\tau}\right)
	\right)\wedge\omega
\end{split}
\]
On complex surfaces, wedging with $\omega$ is injective on 1-forms. Thus
\[
0=\mathrm{d}\left(u-(t-1)^2\mid\!\tau\!\mid^2\right)
+\left(u-(t-1)^2\mid\!\tau\!\mid^2\right)\left(\tau+\bar{\tau}\right).
\]
The Gauduchon condition \eqref{10111} gives $\mathrm d^*(\tau+\bar\tau)=0$. Integrating by parts yields
\[
0=\int_X\left(u-(t-1)^2\mid\!\tau\!\mid^2\right)^2\,\mathrm d^*(\tau+\bar\tau)
=-4\int_X\left(u-(t-1)^2\mid\!\tau\!\mid^2\right)^2\mid\!\tau\!\mid^2.
\]
Since $X$ is connected and $\tau+\bar{\tau}$ is nowhere vanishing, we obtain that
\[
u=(t-1)^2\mid\!\tau\!\mid^2
\]
is a constant.

Denote
\[
\tau^{\#}=g^{i\bar{j}}\bar{T}_{j}\frac{\partial}{\partial z^{i}}.
\]
By the first identity in \eqref{11292}, the vector filed $\tau^{\#}$ is a holomorphic vector filed.

By \eqref{11303} and the second iedntity in\eqref{11292}, we have
\[
\left(\tilde{\tau}+\bar{\tilde{\tau}}\right)\wedge\tilde\omega
=\mathrm d\tilde\omega
=\mathrm d\omega+t(t-1)(\tau+\bar{\tau})\wedge\omega
=\left(t^{2}-t+1\right)(\tau+\bar{\tau})\wedge\tilde\omega,
\]
which imples
\begin{equation}\label{11304}
\tilde{\tau}+\bar{\tilde{\tau}}=\left(t^{2}-t+1\right)(\tau+\bar{\tau}).
\end{equation}
Combining \eqref{11303} and \eqref{11304} yields
\[
\tilde{g}_{i\bar j}g^{i\bar{l}}\bar{T}_{l}
=\left(t^{2}-t+1\right)\bar{T}_{j}=\bar{\tilde{T}}_{j},
\]
which implies $\tilde{\tau}^{\#}=\tau^{\#}$.

Since $\tau^{\#}$ is holomorphic, we have
\[
0=\partial_{\bar{l}}\left(g^{i\bar{j}}\bar{T}_{j}\right)
=\partial_{\bar{l}}\left(\tilde{g}^{i\bar{j}}\bar{\tilde{T}}_{j}\right)
=\tilde{g}^{i\bar{j}}\tilde{\nabla}_{\bar{l}}\bar{\tilde{T}}_{j},
\]
which implies $\tilde\nabla'\tilde\tau=0$. Moreover, we obtain from \eqref{11303}, \eqref{11292} and \eqref{11304} that
\[
\mid\!\tilde\tau\!\mid^2_{\tilde\omega}
=\tilde{g}^{i\bar{j}}\bar{\tilde{T}}_{j}\tilde{T}_{i}
=\left(t^{2}-t+1\right)\mid\!\tau\!\mid^2,
\]
and
\[
\sqrt{-1}\,\bar\partial\tilde\tau
=\left(t^2-t+1\right)\left(\mid\!\tau\!\mid^2\omega-\sqrt{-1}\,\tau\wedge\bar{\tau}\right)
=\mid\!\tilde\tau\!\mid^2_{\tilde\omega}\tilde\omega
-\sqrt{-1}\,\tilde\tau\wedge\bar{\tilde\tau}.
\]
Hence $\tilde\omega$ is Vaisman by \eqref{11291}.

The metric \eqref{11303} is
\[
(\tilde g_{i\bar j})
=
\begin{pmatrix}
	g_{1\bar 1}+\frac{t(t-1)}{\mid\tau\mid^{2}}\mid\!T_{1}\!\mid^2
	& g_{1\bar 2}+\frac{t(t-1)}{\mid\tau\mid^{2}}T_1\bar{T}_2\\
	g_{2\bar 1}+\frac{t(t-1)}{\mid\tau\mid^{2}}\bar{T}_1T_2
	& g_{2\bar 2}+\frac{t(t-1)}{\mid\tau\mid^{2}}\mid\!T_{2}\!\mid^2
\end{pmatrix},
\]
whose curvature is
\[
\begin{split}
	R_{\tilde\nabla}^{T}
	&=\bar{\partial}\left(\partial\tilde{g}\tilde{g}^{-1}\right)\\
&=
\begin{pmatrix}
\left(t^2-t+1\right)\left(\mid\!\tau\!\mid^{2}g_{i\bar j}-T_i\bar T_j\right)
\,\mathrm dz^i\wedge\mathrm d\bar z^j & 0\\
0 & \left(t^2-t+1\right)\left(\mid\!\tau\!\mid^{2}g_{i\bar j}-T_i\bar T_j\right)
\,\mathrm dz^i\wedge\mathrm d\bar z^j
\end{pmatrix}.
\end{split}
\]
Then we get
\[
\sqrt{-1}\Lambda_{\tilde{\omega}}R_{\tilde\nabla}
=\left(t^{2}-t+1\right)\mid\!\tau\!\mid^2 I_{2},
\]
which is equivalent to $\tilde{\omega}$ is second Chern-Einstein.
\end{proof}

\begin{remark}\label{11308}
Under the hypotheses of Lemma \ref{11302}, the metric $\tilde\omega$ in \eqref{11303} is Vaisman and second Chern-Einstein. By \cite[Theorem 2]{GI}, $X$ is a Hopf surface, the canonical Weyl connection of $\tilde\omega$ is flat, and, up to constant rescaling, $\tilde\omega$ is locally isometric to the product of $\mathbb R$ and the round unit sphere $S^3$.

The flat canonical Weyl connection and the closed Lee form give local flat K\"ahler representatives. By \cite[Proposition 5.6]{Calamai}, $\tilde\omega$ is globally conformal to a Boothby metric. Both metrics are Gauduchon, so they differ by a positive constant factor. In particular, the lift of $\tilde\omega$ to the universal
cover is homothetic to \eqref{12034}. For $t\in\{0,1\}$, we have $\tilde\omega=\omega$.
\end{remark}

\begin{proof}[Proof of Theorem \ref{11301}]
Let $\omega$ be a non-K\"ahler Gauduchon metric on a connected compact complex surface $X$ satisfying \eqref{11273}.
	
Since $\tau\not\equiv0$, we obtain from \eqref{06186}, \eqref{06193} and \eqref{11291} that $\omega$ is Vaismann if and only if
	\begin{equation}\label{113014}
	0
	=\int_X\mid\!\partial\tau\!\mid^2
	=\int_X\mid\!\nabla'\tau\!\mid^2
	=\int_X\left\lvert\nabla_{\bar l}T_i+\mid\!\tau\!\mid^2g_{i\bar l}-T_i\bar T_l
	\right\rvert^2.
	\end{equation}
By Lemmas \ref{091310}, \ref{09137} and Corollary \ref{11276},
\begin{equation}\label{113011}
	\begin{split}
	4\int_X\mid\!\nabla'\tau\!\mid^2-2\int_X\mid\!\partial\tau\!\mid^2
	&=\int_X\mid\!\nabla_kT_i+\nabla_iT_k\!\mid^2,\\
	2\int_X\mid\!\partial\tau\!\mid^2
	=\int_X\mid\!\nabla_{\bar l}T_i-\nabla_i\bar T_l\!\mid^2
	&\leq
	4\int_X\left\lvert\nabla_{\bar l}T_i+\mid\!\tau\!\mid^2g_{i\bar l}-T_i\bar T_l
	\right\rvert^2,
	\end{split}
\end{equation}
	where the last inequality follows from
	\[
	\begin{split}
	0
	&\leq\left\lvert\nabla_{\bar l}T_i+\nabla_i\bar T_l
	+2\mid\!\tau\!\mid^2g_{i\bar l}-2T_i\bar T_l\right\rvert^2\\
	&=4\left\lvert\nabla_{\bar l}T_i+\mid\!\tau\!\mid^2g_{i\bar l}-T_i\bar T_l
	\right\rvert^2
		-\mid\!\nabla_{\bar l}T_i-\nabla_i\bar T_l\!\mid^2.
		\end{split}
	\]
	
By the second identity in Proposition \ref{11277},
\begin{equation}\label{113010}
	\begin{split}
		-t(t-1)\int_X\mid\!\partial\tau\!\mid^2
		& = -\left(t^{2}+t-1\right)\left(2\int_X\left\lvert\nabla_{\bar l}T_i+\mid\!\tau\!\mid^2g_{i\bar l}-T_i\bar T_l
		\right\rvert^2-\int_X\mid\!\partial\tau\!\mid^2\right)\\
		& \quad +2\int_X\mid\!\nabla'\tau\!\mid^2-\int_X\mid\!\partial\tau\!\mid^2.
	\end{split}
\end{equation}

	Moreover, by \eqref{10111}, \eqref{11282} and \eqref{11279},
	\begin{equation}\label{113016}
		\int_X\mid\!\partial\tau\!\mid^2
		-\int_X\left\lvert\nabla_{\bar l}T_i+\mid\!\tau\!\mid^2g_{i\bar l}-T_i\bar T_l
		\right\rvert^2
		=-\int_X2\operatorname{Re}\left(g^{i\bar j}g^{k\bar l}\nabla_kT_i\,\bar T_j\bar T_l\right).
	\end{equation}
	If
	\begin{equation}\label{113012}
	2\int_X\mid\!\nabla'\tau\!\mid^2=\int_X\mid\!\partial\tau\!\mid^2,
	\end{equation}
	we obtain from the first identity in \eqref{113011} that
	\[
	\nabla_kT_i+\nabla_iT_k=0,
	\]
	which together with \eqref{113016} implies
	\[
	\int_X\mid\!\partial\tau\!\mid^2
	=
	\int_X\left\lvert\nabla_{\bar l}T_i+\mid\!\tau\!\mid^2g_{i\bar l}-T_i\bar T_l
	\right\rvert^2.
	\]
	Combining \eqref{113010}, \eqref{113012} with the above identity gives
	\begin{equation}\label{113013}
	(2t-1)\int_X\mid\!\partial\tau\!\mid^2=0.
	\end{equation}
	
	For $t\in\bigl[-\tfrac{1}{2}(1+\sqrt{5}),\,0\bigr]$, we obtain from \eqref{113010} that \eqref{113012} holds, which implies \eqref{113013}.
	Since $t\leq0$, it follows that \eqref{113014} holds, i.e., $\omega$ is Vaisman.
	
	For $t\in\bigl(0,\,2-\sqrt{2}\,\bigr]$, if the equality in \eqref{11281} holds,
	we obtain from \eqref{113017} that
	\[
	0=t^2\int_X\mid\!\nabla_kT_i+\nabla_iT_k\!\mid^2
	+2\left(t^2-4t+2\right)\int_X\mid\!\partial\tau\!\mid^2.
	\]
	Since $t>0$ and $t^2-4t+2\geq0$, we have
	\[
	\nabla_kT_i+\nabla_iT_k=0.
	\]
	It follows from \eqref{113011} and \eqref{113016} that
	\[
	2\int_X\mid\!\nabla'\tau\!\mid^2
	=\int_X\mid\!\partial\tau\!\mid^2
	=\int_X\left\lvert\nabla_{\bar l}T_i+\mid\!\tau\!\mid^2g_{i\bar l}-T_i\bar T_l
	\right\rvert^2,
	\]
	which together with the first identity in Proposition \ref{11277} implies
	\[
	0=(1-t)\int_X\mid\!\partial\tau\!\mid^2.
	\]
	Since $t<1$, it follows that \eqref{113014} holds, i.e., $\omega$ is Vaisman.
	
	Conversely, if $\omega$ is Vaisman, we obtain from Lemma \ref{11302} that
	\[
	u=(t-1)^2\mid\!\tau\mid\!^2,
	\]
	which implies the equality in \eqref{11281}.
	
	Whenever $\omega$ is Vaisman, the conclusion follows from Remark \ref{11308}.
\end{proof}

\begin{remark}
At $t=0$, the Vaisman conclusion of Gauduchon-Ivanov \cite[Theorem 2]{GI} also follows from a Bochner formula on $K_X$.

As in \cite[Theorem 3.4]{Yang25}, \eqref{11278} and the closedness of $\rho_\nabla$ give
\[
\partial\bar\partial\left(\left(u-\mid\!\tau\!\mid^{2}\right)\omega\right)=0.
\]
Since $\omega$ is Gauduchon, the maximum principle implies that $u-\mid\!\tau\!\mid^{2}$ is constant. Taking $\partial$ of the Chern--Ricci form in \eqref{11278} and then contracting the covariant derivative gives
\[
g^{p\bar{q}}\nabla_p\nabla_{\bar{q}}\left(\partial_kT_i-\partial_iT_k\right)
=-\left(u-\mid\!\tau\!\mid^{2}\right)\left(\partial_kT_i-\partial_iT_k\right).
\]
Since $s=2u$, the Bochner formula becomes
\[
\Delta\mid\!\partial\tau\!\mid^2
=\left\lvert\nabla'\partial\tau\right\rvert^2+\left(\left(u-\mid\!\tau\!\mid^{2}\right)^2+2\mid\!\partial\tau\!\mid^2\right)\mid\!\tau\!\mid^2.
\]

By \eqref{10111}, the integral of the left hand side vanishes. Since $\tau\not\equiv0$, it follows that $u=\mid\!\tau\!\mid^{2}$. The first identity in Proposition \ref{11277} now gives $\partial\tau=0$. The second identity and \eqref{11291} then give $\nabla^{\mathrm{LC}}(\tau+\bar\tau)=0$. Thus $\omega$ is Vaisman and $u=\mid\!\tau\!\mid^{2}$ is a positive constant.
\end{remark}

\begin{example}\label{11307}
For $\left(\delta_{1}, \delta_{2}\right)\in\mathbb{C}^{2}\setminus\{0\}$ with $\mid\!\delta_{1}\!\mid=\mid\!\delta_{2}\!\mid\neq1$, define the complex surface
\[
	X=\left(\mathbb{C}^{2}\setminus\{0\}\right)/\sim,
\]
where $\left(z^{1}, z^{2}\right)\sim\left(\delta_{1}z^{1}, \delta_{2}z^{2}\right)$. Its underlying smooth manifold is diffeomorphic to $S^3\times S^1$.
	
This is an isosceles Hopf surface in the terminology of Chen and Zheng \cite{ChenZhengHopf}. The family below is the surface case of the Hopf metrics in our earlier work \cite{Yang}; it also follows from the deformation described by Barbaro and Otiman after their Theorem 4.1 in \cite{BO}. We use it here to realize the upper bound in Theorem \ref{11306}.
	
	Consider the Boothby metric $\omega_{B}$ \eqref{12034}. Direct calculations yield
	\[
	\tau+\bar{\tau}=-\mathrm{d}\log\mid\!z\!\mid^2, \quad
	\mid\!\tau\!\mid^{2}=1, \quad
	K_{i\bar j}=g_{i\bar j}.
	\]
	For every $t\in\mathbb{R}$, define
	\[
	\tilde{\omega}
	=\omega_{B}-\frac{t(t-1)}{t^{2}-t+1}\,\sqrt{-1}\,\tau\wedge\bar{\tau}.
	\]
	Direct calculation yields
	\begin{equation}\label{12012}
	\mid\!\tilde\tau\!\mid^2_{\tilde\omega}=\frac{1}{t^2-t+1},\quad
	\rho_{\tilde\nabla}
	=2\left(t^2-t+1\right)\left(
	\mid\!\tilde\tau\!\mid^2_{\tilde\omega}\tilde\omega
	-\sqrt{-1}\,\tilde\tau\wedge\bar{\tilde\tau}\right).
	\end{equation}
	
	The metric $\tilde\omega$ is obtained from the Boothby metric $\omega_{B}$ by rescaling along the complex Lee line by the constant factor $\tfrac{1}{t^{2}-t+1}$. The calculation in the proof of Lemma \ref{11302} shows that $\tilde\omega$ is Vaisman. For a Vaisman surface, the curvature calculation leading to \eqref{11278} gives
	\[
	\kappa_{\tilde\nabla^t}
	=\rho_{\tilde\nabla}
	-2\left(t^{2}-t+1\right)\left(\mid\!\tilde\tau\!\mid^2_{\tilde\omega}\tilde\omega
	-\sqrt{-1}\,\tilde\tau\wedge\bar{\tilde\tau}\right)
	+(t-1)^2\mid\!\tilde\tau\!\mid_{\tilde\omega}^2\tilde\omega,
	\]
	which together with \eqref{12012} yields
	\[
	\kappa_{\tilde{\nabla}^t}=\frac{(t-1)^2}{t^{2}-t+1}\tilde{\omega}.
	\]
	
	Thus, for $t\in\bigl[-1-\sqrt{2},\,-\tfrac{1}{2}(1+\sqrt{5})\bigr)$, $\left(X, \tilde{\omega}\right)$ realizes the upper bound in \eqref{11305}, and for $t\in\bigl[-\tfrac{1}{2}(1+\sqrt{5}),\, 2-\sqrt{2}\,\bigr]$, $\left(X, \tilde{\omega}\right)$ realizes equality in \eqref{11281}.
\end{example}

\section{Proof of Theorem \ref{11306}}\label{12013}

In this section, for $t\in\bigl[-1-\sqrt{2},\,-\tfrac{1}{2}(1+\sqrt{5})\bigr)$, we bound $\int_X u\mid\!\tau\!\mid^2$ from both sides. The upper bound is attained precisely by Vaisman solutions, and the lower equality determines two possible
values of $t$ and the corresponding families of Inoue surfaces.

\begin{lemma}\label{12015}
	 Let $\omega$ be a non-K\"ahler Gauduchon metric on a connected compact
	 complex surface $X$ satisfying \eqref{11273} for $t\in\bigl[-1-\sqrt{2},\,-\tfrac{1}{2}(1+\sqrt{5})\bigr)$. The two-sided estimate \eqref{11305} holds. Equality in its lower bound holds if and only if
	 \begin{equation}\label{12014}
	 	\partial\tau=0,\quad \nabla_{\bar j}T_i=-T_i\bar T_j.
	 \end{equation}
	 In this case, the identities in \eqref{12016} hold.
\end{lemma}

\begin{proof}
	For $t\in\bigl[-1-\sqrt{2},\,-\tfrac{1}{2}(1+\sqrt{5})\bigr)$, we have
	\[
	t^2+t-1>0,\quad t^2-4t+2>0.
	\]
	Hence \eqref{113017} gives the upper bound in \eqref{11305}.
	
	For every $t\in\mathbb R$ for which \eqref{11273} holds, expanding the square by Corollary \ref{11276} and \eqref{11279}, and using the first identity in Proposition \ref{11277} yields
	\begin{equation}\label{12017}
		\begin{split}
			\int_X u\mid\!\tau\!\mid^2
			+\left(t^2+2t-1\right)\int_X\mid\!\tau\!\mid^4
			&=\frac{t^2}{4}\int_X\left\lvert
			\nabla_{\bar l}T_i+\nabla_i\bar T_l+2T_i\bar T_l
			\right\rvert^2\\
			&\quad-\frac{1}{2}\left(t^2+2t-2\right)\int_X\mid\!\partial\tau\!\mid^2.
		\end{split}
	\end{equation}
	For $t\in\bigl[-1-\sqrt{2},\,-\tfrac{1}{2}(1+\sqrt{5})\bigr)$, we have
	\[
	-\left(t^2+2t-2\right)\geq1.
	\]
	Thus \eqref{12017} gives the lower bound in \eqref{11305} for the stated interval. In particular, substituting $t=-1-\sqrt2$ into \eqref{12017} gives
	\[
	\int_X u\mid\!\tau\!\mid^2
	=\frac{1}{4}(1+\sqrt2)^2\int_X\left\lvert\nabla_{\bar l}T_i+\nabla_i\bar T_l
	+2T_i\bar T_l\right\rvert^2
	+\frac12\int_X\mid\!\partial\tau\!\mid^2
	\geq 0.
	\]
	By the second line in \eqref{113011}, the right hand side of \eqref{12017} vanishes precisely when \eqref{12014} holds.

Suppose \eqref{12014} holds holds. We obtain from \eqref{11278} that
\begin{equation}\label{12111}
\rho_\nabla+2\left(t^2+t-1\right)\sqrt{-1}\,\tau\wedge\bar\tau
=\left(u+\left(t^2+2t-1\right)\mid\!\tau\!\mid^2\right)\omega.
\end{equation}
While we get
\[
0=\sqrt{-1}\,\mathrm d^{2}\tau=\sqrt{-1}\,\mathrm d(\tau\wedge\bar\tau).
\]
Thus, by \eqref{06041},
\[
0
=\mathrm d\left(u+\left(t^2+2t-1\right)\mid\!\tau\!\mid^2\right)
+\left(u+\left(t^2+2t-1\right)\mid\!\tau\!\mid^2\right)(\tau+\bar\tau),
\]
which together with the same argument deriving the value of $u$ in Lemma \ref{11302} yields
\[
\left(u+\left(t^2+2t-1\right)\mid\!\tau\!\mid^2\right)(\tau+\bar\tau)=0.
\]

The last two identities give
\[
\mathrm d\left(u+\left(t^2+2t-1\right)\mid\!\tau\!\mid^2\right)=0.
\]
Since $X$ is connected and $\tau$ is nonzero at some point,
\[
u+\left(t^2+2t-1\right)\mid\!\tau\!\mid^2=0. 
\]
Substitution into \eqref{12111} gives \eqref{12016}.
\end{proof}

\begin{lemma}\label{12018}
	Let $\omega$ be a non-K\"ahler Hermitian metric on a connected compact complex surface $X$. Suppose that the identities in \eqref{12014} hold and that $c_1(X)=0$ in $H^2(X,\mathbb R)$. Then $X$ is an Inoue surface of one of the following types: $S_M$, $S^+$ with real construction parameter, or $S^-$. On the universal cover $p:\tilde X\to X$, there exists a positive nonconstant pluriharmonic function $f$ on $\tilde X$ such that $p^*\tau=\partial\log f$.
\end{lemma}
\begin{proof}
By \eqref{12014}, we have
\[
\mathrm d(\tau+\bar\tau)=0,\quad
\sqrt{-1}\,\mathrm d(\tau-\bar\tau)=2\sqrt{-1}\,\tau\wedge\bar\tau.
\]
Thus $\sqrt{-1}\,\tau\wedge\bar\tau$ is an exact semipositive (1,1)-form. If $\eta$ were a K\"ahler form on $X$, positivity and Stokes' theorem would give
\[
0<2\int_X\sqrt{-1}\,\tau\wedge\bar\tau\wedge\eta
=\int_X
\sqrt{-1}\,\mathrm d\left((\tau-\bar\tau)\wedge\eta\right)=0.
\]
Hence $X$ admits no K\"ahler metric and has K\"ahler rank one in the sense of \cite{Brunella}.

If $E\subset X$ were an exceptional curve of the first kind, then the adjunction formula would give
\[
\frac{1}{2\pi}\int_E\rho_\nabla
=2-2g(E)+E^2=1.
\]
Since $c_1(X)=0$ in $H^2(X,\mathbb R)$, the form $\rho_\nabla$ is exact, so its integral over $E$ vanishes. Hence $X$ is minimal.

By
\cite[Corollary 2]{Brunella}, $X$ is therefore a non-K\"ahler elliptic fibration, a Hopf surface, or an Inoue surface.
	
Since $\mathrm d(\tau+\bar\tau)=0$ and $\tilde X$ is simply connected, write $p^*(\tau+\bar\tau)=\mathrm d\phi$ for a smooth real function $\phi$ on $\tilde X$. Put $f=e^\phi$. Then $p^*\tau=\partial\log f$, and by \eqref{12014},
\[
\partial_i\partial_{\bar j}f
=f\left(\nabla_{\bar j}T_i+T_i\bar T_j\right)=0.
\]
Thus $f$ is positive and pluriharmonic. Since $\tau\not\equiv0$, $f$ is nonconstant. For every deck transformation $\gamma$, the difference $\phi\circ\gamma-\phi$ is constant. Hence $f\circ\gamma=\lambda_\gamma f$ for some $\lambda_\gamma>0$. If $\tau+\bar\tau$ were exact on $X$, then $\phi$, and hence $f$, would descend to $X$. This is impossible, since every real pluriharmonic function on a connected compact complex surface is constant.

If $X$ were a Hopf surface, its universal cover would be $\mathbb C^2\setminus\{0\}$. Since this space is simply connected, we could write $f=\operatorname{Re}G$ for a holomorphic function $G$. By Hartogs' theorem, $e^{-G}$ extends holomorphically to $\mathbb C^2$. Since $\mid\!e^{-G}\!\mid=e^{-f}\leq1$, the extension is constant by Liouville's theorem. It follows that $f$ is constant, a contradiction.
	
Suppose that $\pi:X\to B$ is an elliptic fibration with connected fibres. Let $B_{reg}$ be the set of regular values of $\pi$, and put $X_b=\pi^{-1}(b)$ for $b\in B_{reg}$. Since $\sqrt{-1}\,\tau\wedge\bar\tau$ is exact and semipositive, its integral over $X_b$ is zero, and hence its restriction to $X_b$ vanishes. Thus $\tau+\bar\tau$ annihilates vertical vectors on $\pi^{-1}(B_{reg})$. For every vertical vector field $v$, we have
\[
\mathcal L_v(\tau+\bar\tau)
=\mathrm d\left(\iota_v(\tau+\bar\tau)\right)+\iota_v\mathrm d(\tau+\bar\tau)=0.
\]
Since the fibres are connected, $\tau+\bar\tau=\pi^*\beta$ on $\pi^{-1}(B_{reg})$ for a real 1-form $\beta$ on $B_{reg}$.

Let $A(b)=\int_{X_b}\omega$ be the area of the fibre. Using $\mathrm d\omega=(\tau+\bar\tau)\wedge\omega$ and integrating along the fibres,
we obtain
\[
\mathrm dA=\pi_*\left(\mathrm d\omega\right)
=\pi_*\left(\pi^*\beta\wedge\omega\right)=A\beta.
\]
Since $A>0$, it follows that $\tau+\bar\tau=\mathrm d\log(A\circ\pi)$ on $\pi^{-1}(B_{reg})$. Every loop in $X$ can be deformed to avoid the singular and multiple fibres, whose union has real codimension two. Hence all periods of $\tau+\bar\tau$ vanish, contrary to the nonexactness of $\tau+\bar\tau$ on $X$. This excludes elliptic fibrations. Thus $X$ is an Inoue surface.

Finally, $\omega$ is locally conformally K\"ahler by \eqref{06186} and \eqref{12014}. If $X$ is of type $S^+$, its construction parameter is therefore real
by \cite[Theorem 7]{Belgun}.
\end{proof}

\begin{proposition}\label{113050}
On every Inoue surface of type $S_M$, there is a Gauduchon metric for which \eqref{11273} holds precisely for
	\[
	(t,u)\in\left\{\left(-\tfrac{1+\sqrt7}{2},\,\tfrac{\sqrt7}{8}\right),\,
	\left(\tfrac{-1+\sqrt7}{2},\,-\tfrac{\sqrt7}{8}\right)\right\}.
	\]
On every $S^+$ with real construction parameter and on every $S^-$, there is a Gauduchon metric for which \eqref{11273} holds precisely for
	\[
	(t,u)\in\left\{\left(-2,\tfrac14\right),\,
	\left(1,-\tfrac12\right)\right\}.
	\]
Each metric is locally conformally K\"ahler with nonparallel Lee form and attains the lower bound in \eqref{11305} at its negative parameter.
\end{proposition}

\begin{proof}
	Denote
	\[
	(z,w)\in\mathbb C\times\mathbb H,\quad
	v=\operatorname{Im}z,\quad
	y=\operatorname{Im}w.
	\]
	Put $\varepsilon=0$ for $S_M$ and $\varepsilon=1$ for $S^+$ and $S^-$.
	
	Set
	\[
	\eta_\varepsilon=\mathrm dz-\varepsilon\,\frac{v}{y}\,\mathrm dw
	\]
	and
	\begin{equation}\label{113052}
		\omega_\varepsilon
		=y^{1-\varepsilon}\sqrt{-1}\,\eta_\varepsilon\wedge\bar{\eta}_\varepsilon
		+\frac{1}{y^2}\sqrt{-1}\,\mathrm dw\wedge\mathrm d\bar{w}.
	\end{equation}
	Following \cite[Sections 5-7]{TW}, one checks \eqref{113052} defines a Hermitian metric on each of these surfaces.
	
	Let $\nabla_\varepsilon$ denote the Chern connection of $\omega_\varepsilon$. Direct calculation gives
	\[
	\mathrm d\omega_\varepsilon=\mathrm d\log y\wedge\omega_\varepsilon, \quad
	\det(g_{i\bar j})=y^{-1-\varepsilon},\quad
	g^{w\bar w}=y^2.
	\]
	Therefore we get
	\begin{equation}\label{12019}
	\begin{split}
		\tau=\partial\log y,
		& \quad\mid\!\tau\!\mid^2=\frac14,\quad
		\nabla_{\bar j}T_i=-T_i\bar T_j,\\
		\rho_{\nabla_\varepsilon}&=-(1+\varepsilon)\sqrt{-1}\,\tau\wedge\bar\tau.
	\end{split}
	\end{equation}
	Taking the trace of $\nabla_{\bar j}T_i=-T_i\bar T_j$ gives
	\[
	g^{i\bar j}\nabla_{\bar j}T_i=-\mid\!\tau\!\mid^2,
	\]
	so $\omega_\varepsilon$ is Gauduchon by \eqref{10111}. Substituting \eqref{12019} into the curvature formula used to derive \eqref{11278}, we obtain
	\begin{equation}\label{113053}
		F^2_{i\bar j}=-\frac{1}{4}\left(t^2+2t-1\right)\,g_{i\bar j}
		+\left(2t^2+2t-3-\varepsilon\right)T_i\bar T_j.
	\end{equation}
	
	By \eqref{113053}, equation \eqref{11273} holds if and only if
	\[
	\left(u+\tfrac14\left(t^2+2t-1\right)\right)g_{i\bar j}
	=(2t^2+2t-3-\varepsilon)T_i\bar T_j.
	\]
	Since $\operatorname{rank}(g_{i\bar j})=2$ and
	$\operatorname{rank}(T_i\bar T_j)=1$, this identity holds if and only if
	\[
	u+\frac14\left(t^2+2t-1\right)=0,\quad
	2t^2+2t-3-\varepsilon=0.
	\]
	Solving these equations for $\varepsilon=0$ and $\varepsilon=1$ gives the stated pairs $(t,u)$.
	
	In each case the negative root belongs to the interval in Theorem \ref{11306}. By \eqref{12019},
	\[
	u=-\left(t^2+2t-1\right)\mid\!\tau\!\mid^2,
	\]
	which gives equality in the lower bound in \eqref{11305}.
	
	Finally, we obtain from \eqref{11291} and \eqref{12019} that $\omega_\varepsilon$ is locally conformally K\"ahler and
	\[
	\left(\nabla^{\mathrm{LC}}_{\bar j}(\tau+\bar\tau)\right)_i
	=\nabla_{\bar j}T_i+\mid\!\tau\!\mid^2g_{i\bar j}-T_i\bar T_j
	=\frac14\,g_{i\bar j}-2\,T_i\bar T_j.
	\]
	Since $\operatorname{rank}(g_{i\bar j})=2$ and
	$\operatorname{rank}(T_i\bar T_j)=1$, the Lee form is not parallel.
\end{proof}

We now compare an arbitrary metric attaining the lower bound with the metric \eqref{113052} on the same Inoue surface to determine the possible values of $t$.

\begin{lemma}\label{120110}
	Let $\omega$ be a non-K\"ahler Gauduchon metric on a connected compact
	complex surface $X$ satisfying \eqref{11273} for $t\in\bigl[-1-\sqrt{2},\,-\tfrac{1}{2}(1+\sqrt{5})\bigr)$. Suppose that equality holds in the lower bound in \eqref{11305}. Then $X$ is an Inoue surface. In the standard coordinates $(z,w)$ on its universal cover $p:\mathbb C\times\mathbb H\to X$, put $y=\operatorname{Im}w$. Then
	\begin{equation}\label{120111}
		p^*\tau=\partial\log y.
	\end{equation}
	Moreover,
	\[
	2\left(t^2+t-1\right)=
	\begin{cases}
		1, & \text{if $X$ is of type $S_M$},\\
		2, & \text{if $X$ is of type $S^+$ or $S^-$}.
	\end{cases}
	\]
\end{lemma}
\begin{proof}
	By \eqref{12014}, $\sqrt{-1}\,\tau\wedge\bar\tau$ is exact. Hence \eqref{12016} gives $c_1(X)=0$ in real cohomology, and Lemma \ref{12018} applies. Let $F$ be the positive pluriharmonic function in Lemma \ref{12018}. For fixed $w\in\mathbb H$, $F(\cdot\,,w)$ is positive and harmonic on $\mathbb C$, hence constant by Liouville's theorem for positive harmonic functions.
	
	By the deck transformations in \cite[Sections 5-7]{TW}, there is a nonzero real translation $w\mapsto w+a$ and a dilation $w\mapsto\alpha w$ with $\alpha>1$. Since $F(w+a)=\lambda F(w)$ and $F(\alpha w)=\lambda_0F(w)$ for some $\lambda,\lambda_0>0$, we have
	\[
	F(w+\alpha^{-n}a)
	=\lambda_0^{-n}F(\alpha^n w+a)
	=\lambda F(w),\quad n\geq0.
	\]
	Letting $n\to\infty$ gives $\lambda=1$. The resulting periods tend to zero, so $F$ is independent of $\operatorname{Re}w$. Harmonicity gives
	\[
	F=Ay+B, \quad A\ne0.
	\]
	Comparison of coefficients in $F(\alpha w)=\lambda_0 F(w)$ gives $\lambda_0=\alpha$ and $B=0$. Thus
	\[
	F=Ay, \quad A>0, 
	\]
	which proves \eqref{120111}.
	
	Let $\omega_\varepsilon$ be the metrics given by \eqref{113052}. By \eqref{120111}, the two metrics have the same torsion (1,0)-form $\tau$. We obtain \eqref{12016}, \eqref{12019} and the Chern-Weil formula that
	\[
	\left(1+\varepsilon-2\left(t^2+t-1\right)\right)\sqrt{-1}\,\tau\wedge\bar\tau
	=\rho_{\nabla}-\rho_{\nabla_{\varepsilon}}
	=\sqrt{-1}\,\bar\partial\partial
	\log\frac{\det\omega}{\det\omega_\varepsilon},
	\]
	which implies (using $\omega$ is Gauduchon)
	\[
	\left(1+\varepsilon-2\left(t^2+t-1\right)\right)\int_X\mid\!\tau\!\mid^{2}
	=\int_X\sqrt{-1}\,\bar\partial\partial\log\frac{\det\omega}{\det\omega_\varepsilon}\wedge\omega
	=0.
	\]
	Since $\int_X\mid\!\tau\!\mid^{2}>0$, the conclusion follows.
\end{proof}

\begin{proof}[Proof of Theorem \ref{11306}]
Let $\omega$ be a non-K\"ahler Gauduchon metric on a connected compact complex surface $X$ satisfying \eqref{11273} for $t\in\bigl[-1-\sqrt{2},\,-\tfrac{1}{2}(1+\sqrt{5})\bigr)$.
	
Lemma \ref{12015} gives the two inequalities in \eqref{11305}. By \eqref{113017}, equality in the upper bound holds precisely when
\[
	\partial\tau=0, \quad \nabla_kT_i+\nabla_iT_k=0.
\]
In this case, we obtain from \eqref{113011} and the second identity in Proposition \ref{11277} that
\[
	\nabla'\tau=0, \quad
	\nabla_{\bar j}T_i+\mid\!\tau\!\mid^2g_{i\bar j}-T_i\bar T_j=0.
\]
Thus $\omega$ is Vaisman by \eqref{11291}.
	
Conversely, Lemma \ref{11302} gives $u=(t-1)^2\mid\!\tau\!\mid^2$ for every Vaisman solution. Remark \ref{11308} gives the Hopf conclusion, and Example \ref{11307} attains the upper bound for every such $t$.
	
If equality holds in the lower bound, Lemma \ref{12015} gives \eqref{12014} and the two pointwise identities in \eqref{12016}. By \eqref{12014}, the form $\sqrt{-1}\,\tau\wedge\bar\tau$ is exact. Hence \eqref{12016} gives $c_1(X)=0$ in $H^2(X,\mathbb R)$, and Lemma \ref{12018} determines the possible types of $X$. In the stated interval, Lemma \ref{120110} gives $t=-\tfrac12(1+\sqrt7)$ if $X$ is of type $S_M$, and $t=-2$ if $X$ is of type $S^+$ with real construction parameter or of type $S^-$.

Conversely, for each of these pairs $(t,X)$, Proposition \ref{113050} gives a Gauduchon metric on $X$ attaining the lower bound in \eqref{11305}.
\end{proof}

\section{Proofs of Theorems \ref{12021} and \ref{12024}}\label{12106}

In this section, we express $c_1(X)^2$ in terms of $u$, $\tau$ and $\partial\tau$ for every real $t$. At $t=1$, this identity gives a sharp estimate for $\int_X u\mid\!\tau\!\mid^2$ on surfaces admitting no K\"ahler metric, and we construct second Bismut-Einstein metrics on Hopf and Inoue surfaces.

\begin{proof}[Proof of Theorem \ref{12021}]
Let $\omega$ be a Gauduchon metric on a connected compact complex surface $X$ satisfying \eqref{11273} for some $t\in\mathbb{R}$ and some $u\in\mathcal{A}^0_{\mathbb R}(X)$.

Consider the closed real two-form
\[
\Xi=\rho_\nabla-(t-1)\,\sqrt{-1}\,\mathrm{d}(\bar\tau-\tau).
\]
By \eqref{11278},
\[
\Xi=\left(u+\left(t^2+2t-1\right)\mid\!\tau\!\mid^{2}\right)\omega
-2t^2\sqrt{-1}\,\tau\wedge\bar\tau
+(t-1)\sqrt{-1}(\partial\tau-\bar\partial\bar\tau).
\]
A direct calculation (e.g., Chap. 4.4 in \cite{Kobayashi}) gives
\[
\Xi\wedge\Xi
=2\left(\left(u+(2t-1)\mid\!\tau\!\mid^{2}\right)^2-t^4\mid\!\tau\!\mid^4
+(t-1)^2\mid\!\partial\tau\!\mid^2\right)\frac{\omega^2}{2}.
\]
Since
\[
[\Xi]=[\rho_\nabla]=2\pi c_1(X)\in H^2(X,\mathbb R), 
\]
integration gives the conclusion.
\end{proof}

\begin{corollary}
	Let $\omega$ be a non-K\"ahler Gauduchon metric on a connected compact complex surface $X$. Suppose \eqref{11273} holds for some $t\in\mathbb{R}$ and some $u\in\mathcal{A}^0_{\mathbb R}(X)$. If $c_1(X)^2\leq0$, the following inequalities hold
	\begin{equation}\label{12023}
		-(t^2+2t-1)\int_X\mid\!\tau\!\mid^4
		\leq\int_Xu\mid\!\tau\!\mid^2\leq(t-1)^2\int_X\mid\!\tau\!\mid^4.
	\end{equation}
	Both inequalities in \eqref{12023} are strict when $c_1(X)^2<0$.
\end{corollary}
\begin{proof}
	For $c_1(X)^2\leq0$, we obtain from the Cauchy-Schwarz inequality and Theorem \ref{12021} that
	\[
	\begin{split}
		\left(\int_X\left(u+(2t-1)\mid\!\tau\!\mid^{2}\right)\mid\!\tau\!\mid^{2}\right)^2
		&\leq\int_X\mid\!\tau\!\mid^{4}\int_X\left(u+(2t-1)\mid\!\tau\!\mid^{2}\right)^2\\
		&\leq t^4\left(\int_X\mid\!\tau\!\mid^{4}\right)^2,
	\end{split}
	\]
	which implies the inequalities \eqref{12023}.
	
	If $c_1(X)^2<0$, then $\int_X\mid\!\tau\!\mid^{4}>0$ by Theorem \ref{12021}, and the last inequality is strict.
\end{proof}

	Let $\omega$ be a non-K\"ahler Gauduchon metric on a connected compact complex surface $X$ satisfying \eqref{11273} for $t=1$ and some $u\in\mathcal{A}^0_{\mathbb R}(X)$.
	
	We obtain from Theorem \ref{12021} that
	\begin{equation}\label{12025}
		2\pi^2c_1(X)^2=\int_Xu\left(u+2\mid\!\tau\!\mid^{2}\right),
	\end{equation}
	which implies
	\[
	\int_Xu\mid\!\tau\!\mid^{2}+2\int_X\mid\!\tau\!\mid^{4}
	=\frac12\int_X\left(u+2\mid\!\tau\!\mid^{2}\right)^2-\pi^2c_1(X)^2.
	\]

\begin{proof}[Proof of Theorem \ref{12024}, item (1)]
	Since $X$ admits no K\"ahler metric, Kodaira's theorem \cite[Theorem 9]{Kod64} gives $c_1(X)^2\leq0$. Then we obtain from the above two identities that
\[
	\begin{split}
		0\leq\int_X u^2&\leq-2\int_Xu\mid\!\tau\!\mid^{2},\\
		-2\int_X\mid\!\tau\!\mid^{4}&\leq\int_X u\mid\!\tau\!\mid^{2}\leq0.
	\end{split}
\]
If $u\not\equiv0$, equation \eqref{12025} gives
\[
\int_X u\mid\!\tau\!\mid^2=\pi^2c_1(X)^2-\frac12\int_Xu^2
\leq-\frac12\int_Xu^2<0.
\]
Equality in the first inequality holds precisely when $c_1(X)^2=0$.

To see that the coefficient is sharp, take the metric of Proposition \ref{113050} on an Inoue surface of type $S^-$ at $t=1$. For this metric, we have
\[
u=-\frac12, \quad \mid\!\tau\!\mid^2=\frac14, 
\]
which implies
\[
\int_Xu\mid\!\tau\!\mid^2=-\frac18\int_X\frac{\omega^2}{2}
=-\frac12\int_Xu^2.
\]
Thus any coefficient greater than $\tfrac12$ fails for this example.

For the case $u\equiv0$, we obtain from \eqref{12025} that $c_1(X)^2=0$. Since $\tau\not\equiv0$, we obtain from \eqref{11278} that
\begin{equation}\label{12033}
\rho_\nabla=2\left(\mid\!\tau\!\mid^{2}\omega-\sqrt{-1}\,\tau\wedge\bar{\tau}\right)\geq0,
\end{equation}
which implies
\begin{equation}\label{12031}
\deg_\omega K_X
=-\frac{1}{2\pi}\int_X\rho_\nabla\wedge\omega
=-\frac{1}{\pi}\int_X\mid\!\tau\!\mid^{2}<0.
\end{equation}
The Poincar\'e-Lelong formula gives
\[
H^0\left(X,K_X^{\otimes m}\right)=0
\]
for every $m\geq1$. Thus all the plurigenera vanish. By the Enriques Kodaira classification $X$ is of class $\mathrm{VII}$, and $c_1(X)^2=-b_2(X)$ gives $b_2(X)=0$. It is minimal and hence is a Hopf or an Inoue surface \cite{Teleman}.

On every Inoue surface the class $-c_1^{\mathrm{BC}}(X)$ has a nonzero smooth semipositive representative \cite[Section~1]{FTWZ}, which contradicts \eqref{12031}. Thus $X$ is a Hopf surface.

Taking $t=1$ and $u\equiv0$ in the two identities of Proposition \ref{11277}, we obtain
\begin{equation}\label{12032}
	\int_X\mid\!\nabla'\tau\!\mid^2
	=\int_X\left\lvert
	\nabla_{\bar l}T_i+\mid\!\tau\!\mid^2g_{i\bar l}-T_i\bar T_l
	\right\rvert^2
	=\int_X\mid\!\partial\tau\!\mid^2,
\end{equation}
which implies (by \eqref{11291}) that $\partial\tau=0$ if and only if $\nabla^{\mathrm{LC}}(\tau+\bar{\tau})=0$.

If $\nabla^{\mathrm{LC}}(\tau+\bar{\tau})=0$, then $\mid\!\tau\!\mid^{2}$ is a constant and
\[
\nabla_{\bar j}T_i=T_i\bar T_j-\mid\!\tau\!\mid^2g_{i\bar{j}},
\]
which together with \eqref{11022} and \eqref{12033} implies
\[
K_{i\bar j}=R_{i\bar j}+2T_i\bar T_j-\mid\!\tau\!\mid^2g_{i\bar j}
=\mid\!\tau\!\mid^2g_{i\bar j}.
\]
Thus $\omega$ is also second Chern-Einstein. By Remark\ref{11308} with $t=1$, the lift of $\omega$ to the universal cover is homothetic to the Boothby metric \eqref{12034}.

To prove the existence assertion, we first consider a scalar Hopf surface
\[
X_\lambda=\left(\mathbb C^2\setminus\{0\}\right)/\langle z\mapsto\lambda z\rangle,
\quad 0<\mid\!\lambda\!\mid<1.
\]
Let $\pi:X_\lambda\to\mathbb{C}P^{1}$ be the natural projection. Write
\[
\eta_0=\partial\log\mid\!z\!\mid^2,\quad
\Omega=\sqrt{-1}\,\partial\bar\partial\log\mid\!z\!\mid^2, 
\]
identifying the Fubini-Study form with its pullback.

Fix a $\psi\in\mathcal{A}^{0}_{\mathbb{R}}\left(\mathbb{C}P^{1}\right)\setminus\mathbb{R}$ and define
\[
m(\varepsilon)=\frac{\int_{\mathbb{C}P^{1}}e^{\sqrt{-1}\,\varepsilon\psi}\,\Omega}{\int_{\mathbb{C}P^{1}}\Omega}\in\left(\mathbb{C}\setminus\{0\}\right).
\]
Since $\displaystyle\lim_{\varepsilon\to0}m(\varepsilon)=1$, we may fix a sufficiently small $\varepsilon\in\mathbb{R}$ such that $m(\varepsilon)\neq0$.

Since
\[
\int_{\mathbb{C}P^{1}}\left(e^{\sqrt{-1}\,\varepsilon\psi}-m\right)\Omega=0,
\]
there exists a complex-valued $\varphi\in\mathcal{A}^{0}\left(\mathbb{C}P^{1}\right)$ such that
\[
\sqrt{-1}\,\partial\bar\partial\varphi
=\left(e^{\sqrt{-1}\,\varepsilon\psi}-m\right)\Omega.
\]

Define
\[
\eta=m\,\eta_0+\partial\varphi,\quad
\omega=\Omega+\sqrt{-1}\,\eta\wedge\bar\eta.
\]
For $m\ne0$, the vertical Euler field
\[
E=z^\ell\frac{\partial}{\partial z^\ell}
\]
satisfies $\eta(E)=m$. Thus
\[
\Omega+\sqrt{-1}\,\eta\wedge\bar\eta
\]
is positive definite, and $\partial\psi\wedge\eta$ is nonzero above every point at which $\partial\psi\ne0$.

Since
\[
\omega^2=\mid\!m\!\mid^2\omega_B^2,
\]
we obtain that $\omega$ is a Hermitian metric satisfying
\[
\rho_\nabla(\omega)=\rho_\nabla(\omega_B)=2\Omega.
\]
Direct calculation yields
\[
\mathrm d\eta=\sqrt{-1}e^{\sqrt{-1}\,\varepsilon\psi}\Omega, \quad
\mathrm de^{\sqrt{-1}\,\varepsilon\psi}\wedge\Omega=0, 
\]
which implies
\[
\bar\partial\partial\,\omega=\bar\partial\left(-e^{-\sqrt{-1}\,\varepsilon\psi}\eta\wedge\omega\right)=0.
\]
Thus $\omega$ is Gauduchon with
\[
\tau=-e^{-\sqrt{-1}\,\varepsilon\psi}\eta, \quad \mid\!\tau\!\mid^2=1.
\]
Moreover, we get
\[
\rho_\nabla(\omega)
=2\left(\mid\!\tau\!\mid^2\omega-\sqrt{-1}\,\tau\wedge\bar\tau\right).
\]
By \eqref{11278}, the Gauduchon metric $\omega$ satisfies \eqref{11273} with $t=1$ and $u\equiv0$.

Since
\[
\partial\tau
=\sqrt{-1}\,\varepsilon\,e^{-\sqrt{-1}\,\varepsilon\psi}\,\partial\psi\wedge\eta,
\]
and it is direct to check $\partial\psi\wedge\eta\not\equiv0$, the Lee form $\tau+\bar\tau$ is nonclosed.

The construction also works on every isosceles Hopf surface. Indeed, let
\[
A(z^1,z^2)=\left(\delta_1z^1,\,\delta_2z^2\right)
\]
with $0<\mid\!\delta_1\!\mid=\mid\!\delta_2\!\mid<1$. Work on $\mathbb C^2\setminus\{0\}$
with the projection $z\mapsto[z^1:z^2]$, and choose
\[
\psi\left([z^1:z^2]\right)=\frac{\mid\!z^1\!\mid^2}{\mid\!z^1\!\mid^2+\mid\!z^2\!\mid^2}.
\]
The projective transformation induced by $A$ preserves both $\psi$ and the Fubini--Study form $\Omega$. It therefore preserves the unique solution $\varphi$ of the above equation with $\int_{\mathbb{C}P^{1}}\varphi\,\Omega=0$. Since $A^*\eta_0=\eta_0$, the forms $\eta$ and $\omega$ constructed on the cover are $A$-invariant and descend to the quotient. The preceding calculation gives $u\equiv0$ and $\partial\tau\not\equiv0$ on the quotient.
\end{proof}

\begin{proof}[Proof of Theorem \ref{12024}, item (2)]
Denote $\mathcal{Z}=u^{-1}(0)$. If $u\leq0$ and $\mathcal{Z}$ is finite, then
\[
H^0\left(X,K_X^{-m}\right)=0
\]
for every integer $m\geq1$, and $X$ cannot be a Hopf surface.

Taking $t=1$ in \eqref{11278} gives
\[
\rho_\nabla-u\,\omega
=2\left(\mid\!\tau\!\mid^2\omega-\sqrt{-1}\,\tau\wedge\bar\tau\right)\geq0,
\]
which implies
\[
\left(\rho_\nabla-u\,\omega\right)^2=0.
\]
Thus the smallest eigenvalue of $\rho_\nabla$ with respect to $\omega$
is $u$ at every point.

Let $h$ be the Hermitian metric on $K_X^{-1}$ induced by $\omega$. If $\mathcal{Z}$ is nonempty, then there exists a $N\in\mathbb{Z}_{+}$ such that
\[
\mathcal{Z}=\left\{p_{1},\cdots,p_{N}\right\}.
\]
Choose pairwise disjoint holomorphic coordinate neighborhoods $\mathcal{V}_\ell$ with coordinates $z_\ell=\left(z_\ell^1,\,z_\ell^2\right)$ centered at $p_\ell$, $\ell=1,\cdots,N$.

Choose $r_\ell>0$ such that
\[
\left\{\mid\!z_\ell\!\mid=\left(\mid\!z_\ell^1\!\mid^2+\mid\!z_\ell^2\!\mid^2\right)^{1/2}\leq2r_\ell\right\}\subset\mathcal{V}_\ell.
\]
Put
\[
\beta(s)=
\begin{cases}
	e^{-1/s},&s>0,\\
	0,&s\leq0,
\end{cases}
\]
and
\[
\chi(s)=\frac{\beta(4-s)}{\beta(4-s)+\beta(s-1)}.
\]
Then $\chi$ is smooth, $\chi(s)=1$ for $s\leq1$, and $\chi(s)=0$
for $s\geq4$.

Define
\[
\mathcal{U}=\bigcup_{\ell=1}^N\left\{\mid\!z_\ell\!\mid<r_\ell\right\},\quad
\varphi=\sum_{\ell=1}^N
\chi\!\left(\frac{\mid\!z_\ell\!\mid^2}{r_\ell^2}\right)\mid\!z_\ell\!\mid^2,
\]
where each summand is extended by zero outside $\mathcal{V}_\ell$. Then $\varphi$ is a smooth real function on $X$. On $\left\{\mid\!z_\ell\!\mid<r_\ell\right\}$, we have $\varphi=\mid\!z_\ell\!\mid^2$, and hence
\[
\sqrt{-1}\,\partial\bar\partial\varphi
=\sqrt{-1}\sum_{\alpha=1}^2\mathrm dz_\ell^\alpha\wedge\mathrm d\bar z_\ell^\alpha>0.
\]

For $\varepsilon>0$, define
\[
h_\varepsilon=e^{\varepsilon\varphi}h.
\]
Its real Chern curvature form is
\[
\rho_\varepsilon
=\rho_\nabla-\varepsilon\sqrt{-1}\,\partial\bar\partial\varphi.
\]
For each $x\in\mathcal U$, choose a unit eigenvector $\xi\in T_x^{1,0}X$ of $\rho_\nabla$ corresponding to $u(x)$. Then
\[
\lambda_{\min,\omega}(\rho_\varepsilon)(x)
\leq
\left(R_{i\bar j}-\varepsilon\,\partial_i\partial_{\bar j}\varphi\right)\xi^i\bar\xi^j
=u(x)-\varepsilon\,\varphi_{i\bar{j}}\xi^i\bar\xi^j
<0,
\]
since $u(x)\leq0$ and $\sqrt{-1}\,\partial\bar\partial\varphi>0$ on $\mathcal U$.

On $X\setminus\mathcal{U}$, put
\[
\delta=-\max_{X\setminus\mathcal{U}}u>0,\quad
M=\max_X\mid\!\sqrt{-1}\,\partial\bar\partial\varphi\!\mid.
\]
Choose $\varepsilon\in\left(0,\,\delta/(1+M)\right)$. Then on $X\setminus\mathcal{U}$,
\[
\lambda_{\min,\omega}(\rho_\varepsilon)
\leq u+\varepsilon M
\leq-\delta+\varepsilon M<0
\]

If $\mathcal{Z}$ is empty, then $\rho_\nabla$ already has a strictly negative eigenvalue everywhere, and we put
\[
h_\varepsilon=h,\quad \rho_\varepsilon=\rho_\nabla.
\]
Thus in either case $\rho_\varepsilon$ has a strictly negative eigenvalue everywhere on $X$.

If $\sigma$ were a nonzero holomorphic section of $K_X^{-m}$ for some $m\geq1$, then at a maximum point $x$ of $\mid\!\sigma\!\mid^2_{h_\varepsilon^{\otimes m}}$ we would have $\sigma(x)\ne0$ and
\[
m\rho_\varepsilon(x)
=-\sqrt{-1}\,\partial\bar\partial
\log\mid\!\sigma\!\mid^2_{h_\varepsilon^{\otimes m}}(x)\geq0,
\]
contrary to the existence of a strictly negative eigenvalue at $x$. Thus
\[
H^0\left(X,K_X^{-m}\right)=0
\]
for every $m\geq1$.
		
If $X$ were a Hopf surface, it would admit a finite unramified holomorphic cover
\[
p:\hat X\to X
\]
by a primary Hopf surface. The Gauduchon metric $p^*\omega$ satisfies \eqref{11273} with $t=1$ and Einstein factor $p^*u\leq0$. The zero set of $p^*u$ is $p^{-1}(\mathcal{Z})$, which is finite since $p$ is a finite cover. Applying the preceding argument to $\hat X$ gives
\[
H^0\left(\hat X,K_{\hat X}^{-1}\right)=0,
\]
contrary to \cite[Remark 4.3]{TelemanPE}. Hence $X$ cannot be a Hopf surface.
		
Finally, on every Inoue surface of type $S^+$ with real construction parameter and on every Inoue surface of type $S^-$, the Gauduchon metric $\omega$ in Proposition \ref{113050} satisfies
\[
\mid\!\tau\!\mid^2=\frac14,\quad
\rho_\nabla=-2\sqrt{-1}\,\tau\wedge\bar\tau.
\]
Hence at $t=1$ its second Bismut-Ricci form is
\[
\kappa_{\nabla^1}
=-2\sqrt{-1}\,\tau\wedge\bar\tau-2\left(\frac14\,\omega-\sqrt{-1}\,\tau\wedge\bar\tau\right)=-\frac12\,\omega.
\]
Its Lee form is closed and nonparallel by Proposition \ref{113050}.
\end{proof}

For locally conformally K\"{a}hler Gauduchon surfaces, Barbaro and Otiman proved that a nonnegative second Bismut-Einstein factor on a non-K\"{a}hler metric vanishes and that the metric is Vaisman \cite{BO}. The scalar Hopf examples in Theorem \ref{12024} have nonclosed Lee form.

\begin{corollary}\label{12101}
Let $\omega$ be a non-K\"ahler Gauduchon metric on a connected compact complex surface $X$ satisfying \eqref{11273} for $t=1$ and $u=0$. The following conditions are equivalent.
\begin{enumerate}
\item $\partial\tau=0$. \item $\mathrm{d}(\tau+\bar\tau)=0$. \item $\nabla^{\mathrm{LC}}(\tau+\bar\tau)=0$.
\end{enumerate}
If any of the above conditions holds, then $\omega$ is Vaisman, $X$ is a Hopf surface, and the lift of $\omega$ to the universal cover of $X$ is homothetic to the Boothby metric.
\end{corollary}
\begin{proof}
Taking $t=1$ and $u\equiv0$ in Proposition \ref{11277}, we obtain \eqref{12032}. If $\partial\tau=0$, then
\[
\nabla_kT_i=0,\quad
\nabla_{\bar j}T_i+\mid\!\tau\!\mid^2g_{i\bar j}
	-T_i\bar T_j=0.
\]
Thus \eqref{11291} gives
\[
\nabla^{\mathrm{LC}}(\tau+\bar\tau)=0.
\]

Since every parallel 1-form is closed and the (2,0)-component of $\mathrm d(\tau+\bar\tau)$ is $\partial\tau$, the three conditions are equivalent. When these conditions hold, the non-K\"ahler metric $\omega$ is Vaisman.

At $t=1$, the metric in \eqref{11303} is $\omega$ itself. Lemma \ref{11302} and Remark \ref{11308} therefore give the asserted Hopf surface and the description of its universal cover.
\end{proof}

\section{Proofs of Theorems \ref{12041} and \ref{12102}}\label{12107}

In this section, for $t\in(0, t_c]$ we estimate $\deg_\omega K_X$ and show that a non-K\"ahler solution is either Vaisman on a Hopf surface or defined on a rational surface with $1\le c_1(X)^2\le9$. We then exclude the rational case for $t\in(0,\,\tfrac12]$.

\begin{proof}[Proof of Theorem \ref{12041}]
Let $\omega$ be a non-K\"ahler Gauduchon metric on a connected compact complex surface $X$ satisfying \eqref{11273} for some $t\in(0, t_c]$ and some $u\in\mathcal{A}^0_{\mathbb R}(X)$.

Since
\[
p'(t)=-9\left(t-\tfrac{4}{9}\right)^2-\tfrac{11}{9}<0,\quad
p\left(\tfrac{1}{2}\right)=\tfrac{1}{8},\quad
p\left(\tfrac{3}{5}\right)=-\tfrac{1}{125}.
\]
we get $\delta>0$ and $p(t)\ge0$ for $t\in(0, t_c]$. By \eqref{11278},
\begin{equation}\label{12053}
	-\pi\deg_\omega K_X
	=\int_X\left(u+t\mid\!\tau\!\mid^2\right).
\end{equation}
Observe that the derivations of \eqref{113017} and \eqref{113019} do not require the restriction on $t$ in Theorem \ref{11274}. By Proposition \ref{11277} and \eqref{113019}, we have
\begin{equation}\label{12051}
	\begin{split}
	\int_X\left(u-(t-1)^2\mid\!\tau\!\mid^2\right)\mid\!\tau\!\mid^2
	& = -t^2\int_X2\operatorname{Re}\left(g^{i\bar j}g^{k\bar\ell}\nabla_kT_i\bar T_j\bar T_\ell\right)\\
	& \quad -(t-1)\int_X\mid\!\partial\tau\!\mid^2\\
	\frac14\int_X\mid\!\nabla_kT_i+\nabla_iT_k\!\mid^2
	& = -\delta\int_X2\operatorname{Re}\left(g^{i\bar j}g^{k\bar\ell}\nabla_kT_i\bar T_j\bar T_\ell\right)\\
	& \quad +\left(t-\tfrac12\right)\int_X\mid\!\partial\tau\!\mid^2.
	\end{split}
\end{equation}
Expanding the square in Theorem \ref{12021} and using \eqref{12051} gives
\begin{equation}\label{12052}
	\begin{split}
	2\pi^2c_1(X)^2
	& = \int_X\left(u-(t-1)^2\mid\!\tau\!\mid^2\right)^2
	+2t^2\int_X\left(u-(t-1)^2\mid\!\tau\!\mid^2\right)\mid\!\tau\!\mid^2\\
	& \quad +(t-1)^2\int_X\mid\!\partial\tau\!\mid^2\\
	& = \int_X\left(u-(t-1)^2\mid\!\tau\!\mid^2\right)^2 +\left(t^4/(2\delta)\right)\int_X\mid\!\nabla_kT_i+\nabla_iT_k\!\mid^2\\
	& \quad +\left(p(t)/\delta\right)\int_X\mid\!\partial\tau\!\mid^2,
\end{split}
\end{equation}
where we have used
\[
p(t)=t^2(t^2-4t+2)+(t-1)^2\delta.
\]

Since $\omega$ is Gauduchon, it follows from \cite[Lemma 3.2(2)]{Li} that there exists a function $f\in\mathcal A^0_{\mathbb R}(X)$ such that the (1,1)-form
\[
\eta:=\rho_\nabla+\sqrt{-1}\,\partial\bar\partial f
\]
has constant trace:
\[
\Lambda_\omega\eta
=-4\pi\frac{\deg_\omega K_X}{\int_X\omega^2}.
\]

Then we have
\[
4\pi^2c_1(X)^2=\int_X\eta^2
=4\pi^2\frac{\left(\deg_\omega K_X\right)^2}{\int_X\omega^2}
-\int_X\left\lvert\eta-\tfrac12\left(\Lambda_\omega\eta\right)\omega\right\rvert^2.
\]
Combining this with \eqref{12052} and the Cauchy-Schwarz inequality yields
\[
\left(\int_X\left(u-(t-1)^2\mid\!\tau\!\mid^2\right)\right)^{2}
\le\pi^2c_1(X)^2\int_X\omega^{2}
\le\left(\pi\,\deg_\omega K_X\right)^{2}.
\]
By \eqref{12053}, we get
\[
\int_X\left(u-(t-1)^2\mid\!\tau\!\mid^2\right)
=-\pi\deg_\omega K_X-(t^2-t+1)\int_X\mid\!\tau\!\mid^2,
\]
which implies
\[
\left(t^2-t+1\right)\int_X\mid\!\tau\!\mid^2
\left(2\pi\deg_\omega K_X+\left(t^2-t+1\right)\int_X\mid\!\tau\!\mid^2\right)\le0.
\]
Since $\int_X\mid\!\tau\!\mid^2>0$, we have
\[
-2\pi\deg_\omega K_X\ge\left(t^2-t+1\right)\int_X\mid\!\tau\!\mid^2>0.
\]
Equality in the first inequality would imply
\[
\eta=\frac12\left(\Lambda_\omega\eta\right)\omega
=-2\pi\frac{\deg_\omega K_X}{\int_X\omega^2}\,\omega.
\]
Since $\eta$ is closed and $\deg_\omega K_X<0$, it follows that $\mathrm d\omega=0$, a contradiction.

The negativity of $\deg_\omega K_X$ rules out nonzero pluricanonical sections by the divisor formula. Hence $\operatorname{Kod}(X)=-\infty$.

If $c_1(X)^2\leq0$, then the second equality in \eqref{12052} gives $c_1(X)^2=0$ and
\[
u=(t-1)^2\mid\!\tau\!\mid^2,\quad
\nabla_kT_i+\nabla_iT_k=0.
\]
Substituting these into the first equality in \eqref{12052} yields
\[
(t-1)^2\int_X\mid\!\partial\tau\!\mid^2=0.
\]
Since $t<1$, we obtain $\partial\tau=0$. This argument also applies to $t=t_c$, where $p(t_c)=0$. By \eqref{11272},
\[
\nabla_kT_i-\nabla_iT_k
=\partial_kT_i-\partial_iT_k=0.
\]
Thus $\nabla_kT_i=0$.

The second identity of Proposition \ref{11277} and $\delta>0$ then give
\[
\nabla_{\bar j}T_i+\mid\!\tau\!\mid^2g_{i\bar j}-T_i\bar T_j=0.
\]
By \eqref{11291} the Lee form is parallel. Lemma \ref{11302} and Remark \ref{11308} imply that $X$ is a locally conformally flat-K\"{a}hler Hopf surface and $\omega$ is Vaisman, with $u=(t-1)^2\mid\!\tau\!\mid^2$ a positive constant. On this branch,
	\[
	-\pi\deg_\omega K_X=\left(t^2-t+1\right)\int_X\mid\!\tau\!\mid^2.
	\]
This proves the asserted strict bound because
\[
\left(t^2-t+1\right)^2\delta-p(t)=-t^5(t-1)>0.
\]

Suppose now that $c_1(X)^2>0$. By the Enriques-Kodaira classification \cite[Theorem 2.2]{Peters}, the minimal model of a nonrational surface of Kodaira dimension $-\infty$ is either a ruled surface over a curve of genus $g\geq1$ or a surface of class VII.

In the former case, the minimal model has Chern square $8(1-g)\leq0$, and in the latter case it has Chern square $-b_2\leq0$. Each blow-up decreases the Chern square by one. Hence $X$ is rational. Its minimal model has Chern square $9$ or $8$, so
\[
1\leq c_1(X)^2\leq9.
\]

A rational surface admits a K\"ahler metric. Since $\bar\partial\partial\omega=0$, the $\partial\bar\partial$-lemma gives
\[
\partial\omega=\partial\bar\partial\gamma
\]
for some (1,0)-form $\gamma$. Define a $\mathrm{d}$-closed 2-form
\[
\Omega=\omega+\partial\gamma+\bar\partial\bar\gamma
\]
such that
\[
\Omega-\mathrm d(\gamma+\bar\gamma)
\]
has type (1,1). Thus $[\Omega]\in H^{1,1}(X,\mathbb R)$, and
\[
\begin{split}
\int_X\Omega^2
&=\int_X\omega^2+2\int_X\mid\!\partial\gamma\!\mid^2>0,\\
\int_X\rho_\nabla\wedge\Omega
&=-2\pi\deg_\omega K_X.
\end{split}
\]

The Hodge index theorem applied to $[\Omega]$ and $[\rho_\nabla]$ gives
\[
\pi^2c_1(X)^2\left(\int_X\omega^2+2\int_X\mid\!\partial\gamma\!\mid^2\right)
\le\pi^2(\deg_\omega K_X)^2.
\]
Since
\[
\partial\bar{\partial}\bar{\gamma}=-\bar\partial\omega=-\bar\tau\wedge\omega,
\]
integration by parts gives
\[
\begin{split}
0
&<\int_X\mid\!\tau\!\mid^2
=\Bigl|\int_X\tau\wedge\partial\bar{\partial}\bar{\gamma}\Bigr|
=\Bigl|\int_X\partial\tau\wedge\bar{\partial}\bar{\gamma}\Bigr|\\
&\le\left(\int_X\mid\!\partial\tau\!\mid^2\right)^{1/2}
\left(\int_X\mid\!\partial\gamma\!\mid^2\right)^{1/2},
\end{split}
\]
where $\int_X\mid\!\partial\tau\!\mid^2>0$. Applying the Cauchy-Schwarz inequality twice, we obtain
\begin{align*}
&\mathrel{\phantom{=}}
\left\lvert\int_X\left(u-(t-1)^2\mid\!\tau\!\mid^2\right)\right\rvert
+\left(p(t)/\delta\right)^{1/2}\int_X\mid\!\tau\!\mid^2\\
&\le\left(\int_X\left(u-(t-1)^2\mid\!\tau\!\mid^2\right)^2
+\left(p(t)/\delta\right)\int_X\mid\!\partial\tau\!\mid^2\right)^{1/2}
\left(\int_X\frac{\omega^{2}}{2!}+\int_X\mid\!\partial\gamma\!\mid^2\right)^{1/2}\\
&\le -\pi\deg_\omega K_X,
\end{align*}
where the last inequality uses \eqref{12052}, the Hodge index bound and $\deg_\omega K_X<0$.

By the above inequality, we get
\[
-2\pi\deg_\omega K_X
\ge\left(t^2-t+1+\left(p(t)/\delta\right)^{1/2}\right)\int_X\mid\!\tau\!\mid^2.
\]
If equality held, then equality would hold throughout the preceding estimates. Equality in the Cauchy-Schwarz inequality implies that $u-(t-1)^2\mid\!\tau\!\mid^2$ is constant. Moreover, by \eqref{12052} and $t^4/(2\delta)>0$, we have
\[
\nabla_kT_i+\nabla_iT_k=0.
\]
Since
\[
\left(p(t)/\delta\right)^{1/2}<t^2-t+1,
\]
the assumed equality would give
\[
\int_X\left(u-(t-1)^2\mid\!\tau\!\mid^2\right)
=\frac12\left(\left(p(t)/\delta\right)^{1/2}-\left(t^2-t+1\right)\right)
\int_X\mid\!\tau\!\mid^2<0.
\]
Thus the constant $u-(t-1)^2\mid\!\tau\!\mid^2$ would be negative. In the equality case, the skew-symmetry of $\nabla_kT_i$ gives
\[
2\operatorname{Re}\left(g^{i\bar j}g^{k\bar\ell}\nabla_kT_i\bar T_j\bar T_\ell\right)=0,
\]
so the first identity of \eqref{12051} reduces to
	\[
	\int_X\left(u-(t-1)^2\mid\!\tau\!\mid^2\right)\mid\!\tau\!\mid^2
	=-(t-1)\int_X\mid\!\partial\tau\!\mid^2>0,
	\]
contradicting the negativity of the constant. This proves the strict inequality on the rational branch as well.
\end{proof}

\begin{proof}[Proof of Theorem \ref{12102}]
Let $\omega$ be a non-K\"ahler Gauduchon metric on a connected compact complex surface $X$ satisfying \eqref{11273} for some $t\in(0, \tfrac{1}{2}]$ and some $u\in\mathcal{A}^0_{\mathbb R}(X)$.

Since $\tfrac12<t_c$, it suffices by Theorem \ref{12041} to exclude the rational case. Assume that $X$ is rational. As in the proof of Theorem \ref{12041}, choose a (1,0)-form $\gamma=\gamma_{i}\mathrm{d}z^{i}$ such that
\begin{equation}\label{12105}
\bar\partial\partial\gamma=-\tau\wedge\omega.
\end{equation}
The Hodge index estimate obtained there gives
\begin{equation}\label{12103}
2\pi^2c_1(X)^2\int_X\left(1+\mid\!\partial\gamma\!\mid^{2}\right)
\leq\left(\int_X\left(u+t\mid\!\tau\!\mid^2\right)\right)^2.
\end{equation}
We shall prove the strict reverse inequality.

Since $\delta>0$ for $t\in(0, \tfrac{1}{2}]$ and
\[
-p(t)/\delta
=(t-1)\left(2t^{2}-t+1\right)+\left(t^4/\delta\right)(2t-1)
\leq(t-1)\left(2t^{2}-t+1\right),
\]
we obtain from \eqref{12052} that
\begin{equation}\label{12104}
	\int_X\left(\left(u-(t-1)^{2}\mid\!\tau\!\mid^{2}\right)^2-(t-1)\left(2t^{2}-t+1\right)\mid\!\partial\tau\!\mid^2\right)
	\leq 2\pi^2c_1(X)^2.
\end{equation}

By \eqref{12105}, we get
\[
\nabla_{\bar{q}}\left(\partial_k\gamma_{i}-\partial_i\gamma_{k}\right)
=-\sqrt{-1}\left(T_k g_{i\bar{q}}-T_i g_{k\bar{q}}\right),
\]
which implies
\[
\left\lvert\nabla''\left(\partial_k\gamma_{i}-\partial_i\gamma_{k}\right)\right\rvert^2
=\frac{1}{2}g^{i\bar{j}}g^{k\bar{l}}g^{p\bar{q}}\nabla_{\bar q}\left(\partial_k\gamma_i-\partial_i\gamma_k\right)
\nabla_{p}\left(\partial_{\bar{l}}\bar{\gamma}_{j}-\partial_{\bar{j}}\bar{\gamma}_{l}\right)
=\mid\!\tau\!\mid^2
\]
and
\[
g^{p\bar q}\nabla_p\nabla_{\bar{q}}\left(\partial_k\gamma_{i}-\partial_i\gamma_{k}\right)
=\sqrt{-1}(\nabla_kT_i-\nabla_iT_k).
\]
While by \eqref{11278}, we have
\[
g^{p\bar{q}}[\nabla_p,\nabla_{\bar{q}}]\left(\partial_k\gamma_{i}-\partial_i\gamma_{k}\right)
=-2\left(u+t\mid\!\tau\!\mid^2\right)\left(\partial_k\gamma_{i}-\partial_i\gamma_{k}\right).
\]

Combining the above identities yields
\[
\begin{split}
2\Delta\mid\!\partial\gamma\!\mid^{2}
& = g^{i\bar{j}}g^{k\bar{l}}g^{p\bar{q}}\nabla_p\left(\partial_k\gamma_{i}-\partial_i\gamma_{k}\right)\nabla_{\bar{q}}\left(\partial_{\bar{l}}\bar{\gamma}_{j}-\partial_{\bar{j}}\bar{\gamma}_{l}\right)\\
& \quad +4\left(u+t\mid\!\tau\!\mid^{2}\right)\mid\!\partial\gamma\!\mid^{2}+2\mid\!\tau\!\mid^{2}\\
& \quad +4\operatorname{Re}\left(\sqrt{-1}g^{i\bar{j}}g^{k\bar{l}}\nabla_kT_i\left(\partial_{\bar{l}}\bar{\gamma}_{j}-\partial_{\bar{j}}\bar{\gamma}_{l}\right)\right)
\end{split}
\]
By the Cauchy-Schwarz inequality,
\[
\begin{split}
2t^2\left\lvert\nabla\mid\!\partial\gamma\!\mid^2\right\rvert^2
&\leq 2t^2\mid\!\partial\gamma\!\mid^{2}\left(\mid\!\nabla'\partial\gamma\!\mid+\mid\!\tau\!\mid\right)^2\\
&\leq\left(2t^{2}\mid\!\partial\gamma\!\mid^{2}+1\right)\left(\mid\!\nabla'\partial\gamma\!\mid^2+2t^2\mid\!\partial\gamma\!\mid^2\mid\!\tau\!\mid^2\right).
\end{split}
\]
Combining the above gives
\[
\begin{split}
	\frac{1}{2t^2}\Delta\log\left(2t^{2}\mid\!\partial\gamma\!\mid^{2}+1\right)
	&\geq\frac{1}{2t^{2}\,\mid\!\partial\gamma\!\mid^{2}+1}\Bigl(
	2\left(u-t(t-1)\mid\!\tau\!\mid^2\right)\mid\!\partial\gamma\!\mid^{2}+\mid\!\tau\!\mid^2\\
	& \quad +2\operatorname{Re}\left(\sqrt{-1}g^{i\bar{j}}g^{k\bar{l}}\nabla_kT_i\left(\partial_{\bar{l}}\bar{\gamma}_{j}-\partial_{\bar{j}}\bar{\gamma}_{l}\right)\right)\Bigr)\\
	&\geq\mid\!\tau\!\mid^2+\frac{1}{2t^{2}\,\mid\!\partial\gamma\!\mid^{2}+1}\Bigl(
	2\left(u-(t-1)^{2}\mid\!\tau\!\mid^2\right)\mid\!\partial\gamma\!\mid^{2}\\
	& \quad +2\operatorname{Re}\left(\sqrt{-1}g^{i\bar{j}}g^{k\bar{l}}\nabla_kT_i\left(\partial_{\bar{l}}\bar{\gamma}_{j}-\partial_{\bar{j}}\bar{\gamma}_{l}\right)\right)\Bigr).
\end{split}
\]
By \eqref{10111}, integrating the preceding inequality, multiplying by $t^2$, and adding
\[
\int_X\left(u-(t-1)^2\mid\!\tau\!\mid^2\right)
\]
to both sides, we obtain
\[
\begin{aligned}
	\int_X\left(u+(2t-1)\mid\!\tau\!\mid^2\right)
	&\leq \int_X\frac{1}{2t^2\mid\!\partial\gamma\!\mid^2+1}\left(u-(t-1)^2\mid\!\tau\!\mid^2\right)\\
	&\quad-\int_X\frac{2t^2}{2t^2\mid\!\partial\gamma\!\mid^2+1}
	\operatorname{Re}\!\left(
	\sqrt{-1}\,g^{i\bar j}g^{k\bar l}\nabla_kT_i
	\left(\partial_{\bar l}\bar\gamma_j
	-\partial_{\bar j}\bar\gamma_l\right)\right).
\end{aligned}
\]
Integration by parts using \eqref{12105} gives
\[
\begin{split}
	-\int_X\operatorname{Re}\!\left(
	\sqrt{-1}\,g^{i\bar j}g^{k\bar l}\nabla_kT_i
	\left(\partial_{\bar l}\bar\gamma_j
	-\partial_{\bar j}\bar\gamma_l\right)\right)
	&=-\sqrt{-1}\int_X\partial\tau\wedge\bar\partial\bar\gamma\\
	&=\sqrt{-1}\int_X\tau\wedge\bar\tau\wedge\omega
	=\int_X\mid\!\tau\!\mid^2.
\end{split}
\]
Adding $-(t-1)\int_X\mid\!\tau\!\mid^2$ to both sides of the integral inequality therefore yields
\[
\begin{aligned}
	0<\int_X\left(u+t\mid\!\tau\!\mid^2\right)
	&\leq\int_X\frac{1}{2t^2\mid\!\partial\gamma\!\mid^2+1}\left(u-(t-1)^2\mid\!\tau\!\mid^2\right)\\
	&\quad+\int_X\left(t-1-\frac{2t^2}{2t^2\mid\!\partial\gamma\!\mid^2+1}\right)
	\operatorname{Re}\!\left(
	\sqrt{-1}\,g^{i\bar j}g^{k\bar l}\nabla_kT_i
	\left(\partial_{\bar l}\bar\gamma_j
	-\partial_{\bar j}\bar\gamma_l\right)\right),
\end{aligned}
\]
where the strict positivity follows from Theorem \ref{12041}.

Since
\[
\left(t-1-\frac{2t^2}{2t^2\mid\!\partial\gamma\!\mid^2+1}\right)^2
\leq \left(2t^2-t+1\right)
\left(1-t+\frac{2t^2}{\left(2t^2\mid\!\partial\gamma\!\mid^2+1\right)^2}\right),
\]
and
\[
\begin{split}
	\left(2t^2\mid\!\partial\gamma\!\mid^2+1\right)^{2}
	-\left(1+\frac{2t^2}{1-t}\mid\!\partial\gamma\!\mid^2\right)
	&=2t^2\mid\!\partial\gamma\!\mid^2
	\left(\frac{1-2t}{1-t}+2t^2\mid\!\partial\gamma\!\mid^2\right)\\
	&\geq 4t^4\mid\!\partial\gamma\!\mid^4.
\end{split}
\]
applying the Cauchy-Schwarz inequality to the preceding integral estimate and using the pointwise bounds above, we obtain
\[
\begin{split}
	\left(\int_X\left(u+t\mid\!\tau\!\mid^2\right)\right)^2
	&\leq
	\int_X\left(
	\left(u-(t-1)^2\mid\!\tau\!\mid^2\right)^2
	-(t-1)\left(2t^2-t+1\right)\mid\!\partial\tau\!\mid^2
	\right)\\
	&\quad\cdot
	\int_X\left(
	\mid\!\partial\gamma\!\mid^2+\frac{2t^2\mid\!\partial\gamma\!\mid^2-t+1}{(1-t)\left(2t^2\mid\!\partial\gamma\!\mid^2+1\right)^{2}}\right)\\
	&<2\pi^2c_1(X)^2\int_X\left(\mid\!\partial\gamma\!\mid^2+1\right).
\end{split}
\]

By \eqref{12104}, the first integral is bounded above by $2\pi^2c_1(X)^2$. Since $\bar\partial(\partial\gamma)=-\partial\omega\not\equiv0$, the form $\partial\gamma$ is nonzero on a nonempty open set. Thus the second integral is strictly less than $\int_X\left(\mid\!\partial\gamma\!\mid^2+1\right)$, also when $t=\tfrac12$. On the rational branch, Theorem \ref{12041} gives $c_1(X)^2>0$. This contradicts \eqref{12103} and completes the proof.
\end{proof}

\end{document}